\documentclass[11pt]{article}

\usepackage[margin=1in]{geometry}
\usepackage{amsmath,amssymb,amsfonts,amsthm}
\usepackage{amsopn}
\usepackage{booktabs}
\usepackage{graphicx}
\usepackage{epstopdf}
\usepackage{algorithmic}
\usepackage{mathdots}
\usepackage{multirow}
\usepackage[shortlabels]{enumitem}
\usepackage{comment}
\usepackage{rotating}
\usepackage{xcolor}
\usepackage{titlecaps}
\usepackage{caption}
\usepackage{subcaption}
\usepackage{hyperref}
\usepackage[capitalize,nameinlink]{cleveref}

\theoremstyle{plain}
\newtheorem{theorem}{Theorem}[section]
\newtheorem{lemma}[theorem]{Lemma}

\theoremstyle{definition}
\newtheorem{definition}[theorem]{Definition}
\newtheorem{remark}[theorem]{Remark}
\newtheorem{example}[theorem]{Example}
\newtheorem{assumption}[theorem]{Assumption}

\crefname{hypothesis}{Hypothesis}{Hypotheses}

\newcommand{\email}[1]{\texttt{#1}}

\title{On the GMRES convergence theory of block $\alpha$-circulant preconditioners for ParaDiag solvers with applications to evolutionary PDEs}

\author{Xue-lei Lin\thanks{School of Science, Harbin Institute of Technology, Shenzhen 518055, China (\email{linxuelei@hit.edu.cn}).}
\and
Congcong Li\thanks{Department of Mathematics, Hong Kong Baptist University, Kowloon Tong, Hong Kong SAR (\email{22482245@life.hkbu.edu.hk}).}
\and
Sean Y. Hon\thanks{Corresponding author. Department of Mathematics, Hong Kong Baptist University, Kowloon Tong, Hong Kong SAR (\email{seanyshon@hkbu.edu.hk}).}
}

\date{}

\begin{document}
\maketitle

\begin{abstract}
In this work, we present a unified theoretical framework for constructing block $\alpha$-circulant preconditioners for the efficient solution of general block lower triangular Toeplitz systems. Such systems frequently arise in the discretization of partial differential equations, particularly in diagonalization-based parallel-in-time methods. Crucially, our framework and associated convergence analysis are developed specifically for the generalized minimal residual (GMRES) method. Unlike previous studies, which establish convergence results on a case-by-case basis, we provide a systematic approach for determining the appropriate choice of $\alpha$ to ensure mesh-size-independent convergence of preconditioned GMRES for a broad class of block Toeplitz systems. To illustrate the results, we consider two applications---time-fractional diffusion equations and evolutionary advection-diffusion equations---and derive the corresponding choices of $\alpha$. Numerical experiments validate our theoretical findings, demonstrating that the proposed preconditioners significantly accelerate GMRES convergence and lead to computationally efficient solvers.
\end{abstract}



\section{Introduction}\label{introduction}
\label{intro}
Over the past few years, significant progress has been made in developing diagonalization-based parallel-in-time (ParaDiag) preconditioners. Since the foundational work in \cite{doi:10.1137/16M1062016}, this approach has been applied to a wide range of partial differential equations (PDEs), including heat equations \cite{doi:10.1137/20M1316354,LiLinHonWU_2024,zhang2024}, wave equations \cite{doi:10.1137/19M1309869,Lin_Hon_2025}, and fractional diffusion equations \cite{lin2018separable,LiLinHonWU_2024,zhao2023}. More recently, this preconditioning strategy has also been extended to PDE-constrained optimal control problems \cite{Lin_Wu_2024,Hon_Fung_Lin_2026}. A survey can be found in \cite{GanderWuZhou2025}.

Among the various ParaDiag preconditioning strategies, block $\alpha$-circulant preconditioners have received particular attention. This is primarily because the linear systems arising from the aforementioned PDEs exhibit block Toeplitz structures \cite{chan2007introduction}—ranging from simple block bidiagonal forms to fully block lower triangular matrices—depending on the specific equations involved. The core idea behind this preconditioning approach is to exploit these block Toeplitz structures effectively. Previous studies have provided estimates for the choice of $\alpha$ to ensure matrix-size-independent convergence of the generalized minimal residual (GMRES) method \cite{saad2003iterative,Saad_Schultz_1986} when applied to the preconditioned system. However, these estimates were typically derived on a case-by-case basis, tailored to the specific block Toeplitz system arising from a particular PDE.

In this work, we establish a general matrix-size-independent convergence theory for the GMRES solver applied to a preconditioned, nonsingular block lower triangular Toeplitz (BLTT) system. Specifically, we consider a general nonsingular BLTT system, given by
\begin{equation}\label{blttsystem}
	\mathcal{A} \mathbf{u}=\mathbf{f},  
\end{equation}
where $\mathbf{u}$ is the unknown vector, $\mathbf{f}$ is the right-hand side, and
\begin{equation}\label{amatdef}
	\mathcal{A}=\left[\begin{array}{ccccc}
		A_{0} & & & & \\
		A_{1} & \ddots & & & \\
		\vdots & \ddots & \ddots & & \\
		\vdots & \ddots & \ddots & \ddots & \\
		A_{N-1} & \cdots & \cdots & A_{1} & A_{0}
	\end{array}\right]
\end{equation}
is an $MN$ $\times$ $MN$ BLTT matrix with each $A_k$ being an $M\times M$ block.

The block $\alpha$-circulant preconditioner for \eqref{blttsystem} is given by
\begin{equation}\label{bacprecdef}
	\mathcal{C}_{\alpha}  =\left[\begin{array}{ccccc}
		A_{ 0 } & \alpha A_{ N-1 } & \cdots & \cdots & \alpha A_{ 1 } \\
		A_{ 1 } & \ddots & \ddots & \ddots & \vdots \\
		\vdots & \ddots & \ddots & \ddots & \vdots \\
		\vdots & \ddots & \ddots & \ddots & \alpha A_{ N-1 } \\
		A_{ N-1 } & \cdots & \cdots & A_{ 1 } & A_{ 0 }
	\end{array}\right].
\end{equation}

Denote by GL$(K)$ the set of all $K\times K$ invertible matrices. Then, it is well known that GL$(K)$ is an open set for any positive integer $K$. By our assumption, $\mathcal{A}$ is nonsingular, i.e., $\mathcal{A}\in{\rm GL}(MN)$. Moreover, it is clear that
\begin{equation*}
	\lim\limits_{\alpha\rightarrow 0}	\mathcal{C}_{\alpha}=\mathcal{A}.
\end{equation*}
Then, the fact that ${\rm GL}(MN)$ is open indicates that there exists $\alpha_0>0$ such that for any $|\alpha|\in {[0,\alpha_0]}$, it holds $\mathcal{C}_{\alpha}\in {\rm GL}(MN)$. This implies that, for a properly chosen $\alpha$, $\mathcal{C}_{\alpha}$ is invertible, which is a necessary property for a preconditioner.

{Hence, we take $\alpha\in[-\alpha_0,0)\cup(0,\alpha_0]$,} and convert the original BLTT system into the following equivalent form
\begin{equation}\label{precsystem}
	\mathcal{C}_{\alpha}^{-1}\mathcal{A}{\bf u}=\mathcal{C}_{\alpha}^{-1}{\bf f},
\end{equation}
which is the preconditioned system of interest in this work.

\begin{remark}
It is important to note that the $\alpha$-circulant preconditioner considered in this work is different from the classical $\omega$-circulant preconditioners studied for Toeplitz systems
\cite{Bertaccini_Ng_2003,BiniLatoucheMeini,ChanPottsSteidl2001,PottsSteidl2001}.
In the present setting, the parameter \(\alpha\) is chosen to be real and of
sufficiently small magnitude, whereas in the classical \(\omega\)-circulant
setting, \(\omega\) is chosen as a complex number with modulus one. Consequently, the diagonal matrix arising in the decomposition of an \(\omega\)-circulant matrix is unitary, while the corresponding diagonal matrix in the \(\alpha\)-circulant decomposition is generally non-unitary. We therefore use the notation \(\alpha\), rather than \(\omega\), to emphasize that the parameter is real in our GMRES convergence analysis.
\end{remark}

In the rest of this article, we will provide several theoretical properties of the preconditioned matrix $\mathcal{C}_{\alpha}^{-1}\mathcal{A} $.

\section{General case}\label{sec:main}

To establish a general matrix-size-independent convergence theory for the GMRES solver applied to the preconditioned system \eqref{precsystem}, we first introduce Lemma \ref{gmrescvglm}.

For any Hermitian matrices ${\bf C}_1, {\bf C}_2 \in \mathbb{C}^{k \times k}$, we denote ${\bf C}_2 \succ {\bf C}_1$ (or ${\bf C}_2 \succeq {\bf C}_1$) if ${\bf C}_2 - {\bf C}_1$ is positive definite (or positive semi-definite), respectively. In particular, we write ${\bf C}_2 \succ {\bf O}$ (or ${\bf C}_2 \succeq {\bf O}$) if ${\bf C}_2$ itself is positive definite (or positive semi-definite). Similarly, the notations ${\bf C}_1 \prec {\bf C}_2$ (or ${\bf C}_1 \preceq {\bf C}_2$) and ${\bf O} \prec {\bf C}_2$ (or ${\bf O} \preceq {\bf C}_2$) carry the same meanings as ${\bf C}_2 \succ {\bf C}_1$ (or ${\bf C}_2 \succeq {\bf C}_1$) and ${\bf C}_2 \succ {\bf O}$ (or ${\bf C}_2 \succeq {\bf O}$), respectively.

For a Hermitian matrix ${\bf C}$, denote by $\lambda_{\min}({\bf C})$ and $\lambda_{\max}({\bf C})$ the smallest and largest eigenvalues of ${\bf C}$, respectively.

{For any matrix ${\bf Z}\in\mathbb{C}^{m\times m}$, denote
\begin{equation*}
	\mathcal{H}({\bf Z}):=\frac{{\bf Z}+{\bf Z}^{*}}{2},\quad \mathcal{S}({\bf Z}):=\frac{{\bf Z}-{\bf Z}^{*}}{2}.
\end{equation*}}

\begin{lemma}\textnormal{\cite[(1.1)]{beckermann2005some}}\label{gmrescvglm}
	Let ${\bf \Xi}{\bf q}={\bf w}$ be a square linear system with $\mathcal{H}({\bf \Xi})\succ{\bf O}$. Then, the residuals of the iterates generated by applying GMRES to solve ${\bf \Xi}{\bf q}={\bf w}$ satisfy
	\begin{equation*}
		||{\bf r}_k||_2\leq\left(1-\frac{\lambda_{\min}(\mathcal{H}({\bf \Xi}))^2}{||{\bf \Xi}||_2^2}\right)^{k/2}||{\bf r}_0||_2,
	\end{equation*}
	where ${\bf r}_k={\bf w}-{\bf \Xi}{\bf q}_k$ with ${\bf q}_k$ $(k\geq 1)$ being the approximate solution at the $k$th GMRES iteration and ${\bf q}_0$ being an arbitrary initial guess.
\end{lemma}
	
Denote 
\begin{equation*}
\mathcal{R}=\left[\begin{array}{cccc}
O	  &  A_{ N-1 } & \cdots &  A_{ 1 } \\
   & \ddots  & \ddots & \vdots \\
  &  &O&  A_{ N-1 } \\
 & & & O
\end{array}\right]
\end{equation*}	
Then, we have
\begin{equation*}
\mathcal{C}_{\alpha}=\mathcal{A}+\alpha\mathcal{R}.
\end{equation*}	
Therefore,
\begin{equation}\label{precedmatdecompos}
	\mathcal{C}_{\alpha}^{-1}\mathcal{A}=	\mathcal{C}_{\alpha}^{-1}(\mathcal{C}_{\alpha}-\alpha\mathcal{R})=I_{MN}-\alpha\mathcal{C}_{\alpha}^{-1}\mathcal{R},
\end{equation}
where $I_k$ denotes the $k\times k$ identity matrix.

\begin{lemma}\label{mainlm}
	Suppose $\mathcal{C}_{\alpha}^{-1}$ exists and $|\alpha|||\mathcal{C}_{\alpha}^{-1}\mathcal{R}||_2\leq \theta<1$. Then, 
	the residuals of the iterates generated by applying GMRES to solve the preconditioned system \eqref{precsystem} satisfy
	\begin{equation*}
		||{\bf r}_k||_2\leq\left(\frac{2\sqrt{\theta}}{1+\theta}\right)^{k}||{\bf r}_0||_2,
	\end{equation*}
	where ${\bf r}_k=\mathcal{C}_{\alpha}^{-1}{\bf f}-\mathcal{C}_{\alpha}^{-1}\mathcal{A}{\bf u}_k$ with ${\bf u}_k~(k\geq 1)$ being the approximate solution at the $k$th GMRES iteration and ${\bf u}_0$ being an arbitrary initial guess.
\end{lemma}
\begin{proof}
	First, we show that the Hermitian part of the preconditioned matrix, $\mathcal{H}(\mathcal{C}_{\alpha}^{-1}\mathcal{A})$, is positive definite. By \eqref{precedmatdecompos}, we have
	\begin{equation*}
		\mathcal{H}(\mathcal{C}_{\alpha}^{-1}\mathcal{A})=I_{MN}-\frac{\alpha}{2}[\mathcal{C}_{\alpha}^{-1}\mathcal{R}+(\mathcal{C}_{\alpha}^{-1}\mathcal{R})^{{\top}}].
	\end{equation*}
	Therefore,
	\begin{align*}
		\mathcal{H}(\mathcal{C}_{\alpha}^{-1}\mathcal{A})&\succeq  I_{MN}-\frac{|\alpha|}{2}||\mathcal{C}_{\alpha}^{-1}\mathcal{R}+(\mathcal{C}_{\alpha}^{-1}\mathcal{R})^{{\top}}||_2I_{MN}\\
		&\succeq  I_{MN}-\frac{|\alpha|}{2}[||\mathcal{C}_{\alpha}^{-1}\mathcal{R}||_2+||(\mathcal{C}_{\alpha}^{-1}\mathcal{R})^{{\top}}||_2]I_{MN}\\
		&=  I_{MN}-|\alpha|||\mathcal{C}_{\alpha}^{-1}\mathcal{R}||_2I_{MN}\succeq (1-\theta)I_{MN}\succ{\bf O}.
	\end{align*}
	Hence, Lemma \ref{gmrescvglm} is applicable to the linear system \eqref{precsystem}.
	
	Moreover, \eqref{precedmatdecompos} also implies that
	\begin{align*}
		||\mathcal{C}_{\alpha}^{-1}\mathcal{A}||_2&\leq ||I_{MN}||_2+{|\alpha|}||\mathcal{C}_{\alpha}^{-1}\mathcal{R}||_2\leq 1+\theta.
	\end{align*}
	Then, Lemma \ref{gmrescvglm} implies that
	\begin{equation*}
		||{\bf r}_k||_2\leq\left[1-\frac{(1-\theta)^2}{(1+\theta)^2}\right]^{k/2}||{\bf r}_0||_2=\left(\frac{2\sqrt{\theta}}{1+\theta}\right)^{k}||{\bf r}_0||_2.
	\end{equation*}
	The proof is complete.
\end{proof}

Denote
\begin{equation*}
F(\alpha)=\mathcal{A}+\alpha\mathcal{R},\quad \alpha\in\mathbb{C}.
\end{equation*}
As noted above, the image $F([-\alpha_0,\alpha_0])\subset {\rm GL}(MN)$.
Define $\iota$: ${\rm GL}(K)\rightarrow {\rm GL}(K)$ by $\iota({X}):={X}^{-1}$ for any positive integer $K$.

Now, define
\begin{equation*}
g(\alpha):=||\mathcal{C}_{\alpha}^{-1}\mathcal{R}||_2, \quad \alpha\in[-\alpha_0,\alpha_0].
\end{equation*}
Then, $g(\alpha)$ can be written in a composite form
\begin{equation*}
g(\alpha)=||(\iota\circ F(\alpha))\times \mathcal{R}||_2,
\end{equation*}
where $\circ$ denotes function composition and ``$\times$" denotes matrix multiplication. 
{Since $F$ is an affine operator with respect to $\alpha$, it is clearly continuous on $[-\alpha_0,\alpha_0]$.}
It is well known that $\iota(\cdot)$ is a continuous operator on ${\rm GL}(K)$ for any positive integer $K$. Therefore, $\iota(\cdot)$ is continuous on the image $F([-\alpha_0,\alpha_0])$, a subset of ${\rm GL}(MN)$. Moreover, $\mathcal{R}$ is independent of $\alpha$. Hence, $(\iota\circ F(\alpha))\times \mathcal{R}$ is continuous with respect to $\alpha$ for ${\alpha \in[-\alpha_0,\alpha_0]}$. Since the spectral norm $||\cdot||_2$ on the whole matrix space is continuous, the image $\iota(F([-\alpha_0,\alpha_0]))\times \mathcal{R}$. Therefore, $g(\cdot)$ is a continuous function on the compact set $[-\alpha_0,\alpha_0]$ and hence has a finite upper bound, i.e.,
\begin{equation*}
c_0:=\sup\limits_{\alpha \in [-\alpha_0,\alpha_0]}g(\alpha)<+\infty.
\end{equation*}
This implies
\begin{equation}\label{calphainv2normbd}
\sup\limits_{|\alpha|\in(0,\alpha_0]}||\mathcal{C}_{\alpha}^{-1}\mathcal{R}||_2=\sup\limits_{{|\alpha|}\in(0,\alpha_0]}g(\alpha)\leq \sup\limits_{\alpha\in[-\alpha_0,\alpha_0]}g(\alpha)=c_0<+\infty.
\end{equation}

\begin{theorem}\label{generalcvgthm}
For any $\delta\in(0,1)$, take $|\alpha|\in(0, b_{\delta}]$, where $b_{\delta}=\min\left\{\alpha_0,\delta/c_0\right\}$.
Then, 
the residuals of the iterates generated by applying GMRES to solve the preconditioned system \eqref{precsystem} satisfy
\begin{equation*}
	||{\bf r}_k||_2\leq\left(\frac{2\sqrt{\delta}}{1+\delta}\right)^{k}||{\bf r}_0||_2,
\end{equation*}
where ${\bf r}_k=\mathcal{C}_{\alpha}^{-1}{\bf f}-\mathcal{C}_{\alpha}^{-1}\mathcal{A}{\bf u}_k$ with ${\bf u}_k~(k\geq 1)$ being the approximate solution at the $k$th GMRES iteration and ${\bf u}_0$ being an arbitrary initial guess.
\end{theorem}
\begin{proof}
{Since $|\alpha|\in(0, b_{\delta}]\subset(0,\alpha_0]$,} $\mathcal{C}_{\alpha}^{-1}$ exists. \eqref{calphainv2normbd} implies that $||\mathcal{C}_{\alpha}^{-1}\mathcal{R}||_2\leq c_0$. Hence, 
\begin{equation*}
|\alpha|||\mathcal{C}_{\alpha}^{-1}\mathcal{R}||_2\leq b_{\delta}||\mathcal{C}_{\alpha}^{-1}\mathcal{R}||_2\leq (\delta/c_0)c_0=\delta<1.
\end{equation*}
Then, Lemma \ref{mainlm} implies that 
\begin{equation*}
	||{\bf r}_k||_2\leq\left(\frac{2\sqrt{\delta}}{1+\delta}\right)^{k}||{\bf r}_0||_2.
\end{equation*}
The proof is complete.
\end{proof}	

Theorem \ref{generalcvgthm} establishes a general convergence result for
GMRES applied to the block \(\alpha\)-circulant preconditioned system.
Nevertheless, the admissible bound on \(\alpha\) involves the constant
\(c_0\), which is defined implicitly through
\(\|\mathcal{C}_{\alpha}^{-1}\mathcal{R}\|_2\) and is therefore difficult to
compute in practice. To obtain more useful parameter-selection criteria, we
next consider two important cases.

The first case assumes that the blocks \(A_k\) are Hermitian and mutually
commuting. This structure appears naturally in diffusion-type problems, such
as time-fractional diffusion equations, where the spatial operator is
Hermitian and the temporal convolution weights give rise to scalar multiples
of the identity matrix in the off-diagonal blocks. In this setting, the blocks
can be simultaneously unitarily diagonalized, which reduces the analysis to a
collection of scalar \(\alpha\)-circulant systems and leads to an explicit
bound for \(\alpha\).

The second case does not require the blocks \(A_k\) to be Hermitian. This
case is motivated by evolutionary PDEs with nonsymmetric spatial
discretizations, such as advection-diffusion equations discretized by upwind
schemes. Since simultaneous diagonalization is no longer available, we instead
use the positivity of the Hermitian part \(\mathcal{H}(\mathcal{A})\) to
control \(\|\mathcal{C}_{\alpha}^{-1}\mathcal{R}\|_2\). This yields a
computable admissible range for \(\alpha\) and provides a convergence
guarantee for nonsymmetric BLTT systems.

These two cases demonstrate how the abstract result in Theorem
\ref{generalcvgthm} can be specialized to obtain practical and verifiable
choices of \(\alpha\) for ParaDiag solvers applied to evolutionary PDEs.

\section{Estimating $\alpha$ when the blocks $A_k$ are Hermitian}\label{subsec:2.1}
In this subsection, we investigate a simple bound for $\alpha$ under the following assumptions. 

\begin{definition}\label{normalmatabsdef}
	For a normal matrix ${\bf H}\in\mathbb{C}^{K\times K}$, its absolute value is defined as \[|{\bf H}|:={\bf Q}^*{\rm diag}(|\lambda_i|)_{i=1}^{K}{\bf Q},\] where ${\bf H}={\bf Q}^*{\rm diag}(\lambda_i)_{i=1}^{K}{\bf Q}$ is the unitary diagonalization form of ${\bf H}$.
\end{definition}

\begin{assumption}\label{akassumps}
	\begin{itemize}
	\item[(i)] The blocks $A_{k}$ are Hermitian;
    \item[(ii)] The blocks $A_{k}$ commute with one another;
    \item[(iii)] There exists a positive constant $\hat{c}$ such that
\begin{equation*}
	\lambda_{\min }\left(|A_{0}|-\sum_{i=1}^{N-1}\left|A_{i}\right|\right) \geq \hat{c} > 0.
\end{equation*}
	\end{itemize}
\end{assumption}

We next explain why Assumption \ref{akassumps} is naturally satisfied for a
large class of all-at-once systems arising from evolutionary PDEs. In many
diffusion-type problems, a finite element spatial discretization leads to a mass
matrix \(M_m\) and a stiffness matrix \(K_m\). For self-adjoint elliptic
operators, \(M_m\) is Hermitian positive definite and \(K_m\) is Hermitian
positive semidefinite, or positive definite after suitable boundary conditions are imposed. After temporal discretization, the coefficient matrices in the
all-at-once formulation often have the form
\[
	A_0=\omega_0 M_m+K_m,\qquad
	A_k=\omega_k M_m,\quad k=1,\ldots,{N}-1,
\]
where \(\{\omega_k\}\) are real temporal discretization weights. This block
structure appears, for example, in parabolic diffusion equations and
time-fractional diffusion equations, where the time discretization produces
scalar convolution weights and the spatial discretization contributes the
fixed mass and stiffness matrices. When a finite difference discretization is
used instead, the mass matrix is simply the identity matrix, i.e.,
\(M_m=I_m\), and the same structure reduces to
\[
	A_0=\omega_0 I_m+K_m,\qquad
	A_k=\omega_k I_m,\quad k=1,\ldots,{N}-1.
\]

First, Assumption \ref{akassumps}(i) requires each block \(A_k\) to be
Hermitian. This condition is satisfied in the above setting because \(M_m\)
and \(K_m\) are Hermitian and the temporal weights \(\omega_k\) are real. In the finite difference case, this is even more
direct, since \(M_m=I_m\).

Second, Assumption \ref{akassumps}(ii) requires the blocks \(A_k\) to commute
with each other. In the original finite element variables, this property is
not automatic, since in general \(M_mK_m\neq K_mM_m\). Indeed,
\[
	A_0A_k=(\omega_0M_m+K_m)(\omega_kM_m),
	\qquad
	A_kA_0=(\omega_kM_m)(\omega_0M_m+K_m),
\]
and these two products are equal only if \(K_mM_m=M_mK_m\). To obtain the
commuting structure required in Assumption \ref{akassumps}, we use the
standard mass-matrix normalization. Since \(M_m\) is Hermitian positive
definite, we define
\[
	\widetilde{K}_m=M_m^{-1/2}K_mM_m^{-1/2}.
\]
Equivalently, after applying the congruence transformation induced by
\(M_m^{-1/2}\), the block coefficients become
\[
	\widetilde{A}_0
	=
	M_m^{-1/2}A_0M_m^{-1/2}
	=
	\omega_0 I_m+\widetilde{K}_m,\qquad
	\widetilde{A}_k
	=
	M_m^{-1/2}A_kM_m^{-1/2}
	=
	\omega_k I_m,\quad k=1,\ldots,{N}-1.
\]
Thus all transformed blocks are generated by the single Hermitian matrix
\(\widetilde{K}_m\). More generally, they can be regarded as matrix functions of
\(\widetilde{K}_m\),
\[
	\widetilde{A}_k=p_k(\widetilde{K}_m),
	\qquad k=0,1,\ldots,{N}-1,
\]
with \(p_0(z)=\omega_0+z\) and \(p_k(z)=\omega_k\) for \(k\geq 1\).
Consequently, the transformed blocks commute:
\[
	\widetilde{A}_k\widetilde{A}_\ell
	=
	p_k(\widetilde{K}_m)p_\ell(\widetilde{K}_m)
	=
	p_\ell(\widetilde{K}_m)p_k(\widetilde{K}_m)
	=
	\widetilde{A}_\ell\widetilde{A}_k.
\]

Third, Assumption~\ref{akassumps}(iii) can be verified for important diffusion-type models by combining the sign and summability properties of the temporal weights with the positive definiteness of the spatial operator. In particular, for the time-fractional diffusion equation discretized by the L1 scheme, the uniform dominance condition in this assumption is satisfied. This verification is carried out explicitly in the following subsection.

These assumptions are therefore not merely technical. They reflect the
structure of many finite element discretizations of evolutionary PDEs. In such problems, the time direction produces a Toeplitz or
convolutional coupling through real scalar weights, while the spatial
direction is governed by the Hermitian pair \((M_m,K_m)\). After the standard
\(M_m^{-1/2}\)-normalization, the relevant spatial operator becomes the single
Hermitian matrix \(\widetilde{K}_m=M_m^{-1/2}K_mM_m^{-1/2}\), and all
transformed temporal blocks are functions of this matrix. Consequently,
Assumption \ref{akassumps} provides an appropriate abstract framework for the
ParaDiag analysis of all-at-once systems arising from heat equations,
subdiffusion equations, and time-fractional diffusion equations with
self-adjoint elliptic spatial operators.

Denote 
\begin{equation*}
	H_\alpha^{(k)}=\left[\begin{array}{cc}0 & \alpha I_k \\ I_{N-k} & 0\end{array}\right] \in \mathbb{C}^{N \times N},~ 1\leq k\leq N-1.
\end{equation*}
Then, it is straightforward to verify that
\begin{align}
&	\mathcal{A}  =I_N \otimes A_{0}+\sum_{k=1}^{N-1} H_0^{(k)} \otimes A_{k} \label{atensorform}\\
&\mathcal{C}_{\alpha}=I_N \otimes A_{0}+\sum_{k=1}^{N-1} H_{\alpha}^{(k)} \otimes A_{k}\label{calphatensorform}
\end{align}

Assumptions \ref{akassumps} (i)--(ii) imply that the blocks $A_k$ are simultaneously unitarily diagonalizable; that is, there exists a unitary matrix $ U\in\mathbb{C}^{M\times M}$ such that 
\begin{equation*}
	A_{k}=U\Lambda_k U^{*},\quad \Lambda_k={\rm diag}(\lambda_{k,i})_{i=1}^{M}\in\mathbb{C}^{M\times M},\quad k=0,1,...,N-1.
\end{equation*}
With the diagonalization formula \cite{BiniLatoucheMeini,Bertaccini_Ng_2003}, we then have
\begin{align*}
	&\mathcal{C}_{\alpha}=(I_N \otimes U) \left(I_N\otimes \Lambda_{0}+\sum_{k=1}^{N-1} H_{\alpha}^{(k)} \otimes\Lambda_{k}\right)(I_N \otimes U)^{*} .
\end{align*}
Let $\Pi\in\mathbb{C}^{MN\times MN}$ be the following permutation matrix, which exchanges the ordering of the Kronecker product:
\begin{equation*}
	\Pi({A}\otimes {B})\Pi^{{\top}}={B}\otimes {A},\quad \forall {A}\in\mathbb{C}^{M\times M},~\forall{B}\in\mathbb{C}^{N\times N}.
\end{equation*}

Then, it is clear that
\begin{align*}
&	\mathcal{C}_{\alpha}=({I}_N\otimes U)\Pi\left(\Lambda_0\otimes{I_N}+\sum\limits_{k=1}^{N-1}\Lambda_k\otimes  H_{\alpha}^{(k)} \right)\Pi^{{\top}}({I}_N\otimes U)^{*}.
\end{align*}
Denote 
 \begin{align}\label{def:C_ai}
{C}_{\alpha, i}=\left[\begin{array}{ccccc}
		\lambda_{0,i}& \alpha \lambda_{N-1,i} & \cdots & \cdots & \alpha \lambda_{1,i} \\
		\lambda_{1,i} & \ddots & \ddots & \ddots & \vdots \\
		\vdots & \ddots & \ddots & \ddots & \vdots \\
		\vdots & \ddots & \ddots & \ddots & \alpha \lambda_{N-1,i} \\
		\lambda_{N-1,i}  & \cdots & \cdots & \lambda_{1,i} & \lambda_{0,i}
	\end{array}\right] \in \mathbb{C}^{N \times N}.
\end{align}
Now, it is straightforward to verify that
\begin{equation*}
{C}_{0, i}=\Lambda_0\otimes I_N+\sum\limits_{k=1}^{N-1}\Lambda_k\otimes  H_{0}^{(k)},\quad {C}_{\alpha, i}=\Lambda_0\otimes I_N+\sum\limits_{k=1}^{N-1}\Lambda_k\otimes  H_{\alpha}^{(k)}.
\end{equation*}
Therefore,
\begin{align}
&	\mathcal{C}_{\alpha}=({I}_N\otimes U)\Pi{\rm blockdiag}({C}_{\alpha, i})_{i=1}^{M}\Pi^{{\top}}({I}_N\otimes U)^{*}.\label{calphablockdiagform}
\end{align}
Similarly, one can show that
\begin{equation}\label{rmatblockdiagform}
\mathcal{R}=({I}_N\otimes U)\Pi{\rm blockdiag}(R_{i})_{i=1}^{M}\Pi^{{\top}}({I}_N\otimes U)^{*},
\end{equation}
where
\begin{equation}\label{def:R_i}
R_{ i}=\left[\begin{array}{cccc}
	0	  &  \lambda_{N-1,i}& \cdots &  \lambda_{1,i} \\
	& \ddots  & \ddots & \vdots \\
	&  &0&  \lambda_{ N-1,i } \\
	& & & 0
\end{array}\right] \in \mathbb{C}^{N \times N}.
\end{equation}
By Assumption \ref{akassumps} (iii), we see that
\begin{equation}\label{lambda0idomneq}
|\lambda_{0,i}|-\sum\limits_{k=1}^{N-1}|\lambda_{k,i}|\geq \hat{c}>0,\quad i=1,2,...,M.
\end{equation}
Therefore, for $|\alpha|\in[0,1]$, $C_{\alpha,i}$ is strictly diagonally dominant, which guarantees the invertibility of $\mathcal{C}_{\alpha}$ for $|\alpha|\in(0,1]$.

For ${\bf C}\in\mathbb{C}^{K\times K}$, denote
\begin{equation*}
\mathcal{D}({\bf C}):=\min\limits_{1\leq i\leq K}\left|{\bf C}(i,i)\right|-\sum\limits_{j=1,j\neq i}^{{K}}\left|{\bf C}(i,j)\right|.
\end{equation*}
Clearly, for a strictly diagonally dominant matrix ${\bf C}$, it holds $\mathcal{D}({\bf C})>0$.
\begin{lemma}\textnormal{(see \cite{varah1975})}\label{inftynormestilem}
	For a strictly diagonally dominant matrix ${\bf C}\in\mathbb{C}^{m\times m}$, it holds
	\begin{equation*}
		||{\bf C}^{-1}||_{\infty}\leq \frac{1}{\mathcal{D}({\bf C})}.
	\end{equation*}
\end{lemma}

For a square matrix ${\bf C}$, denote by $\rho({\bf C})$ the spectral radius of ${\bf C}$.
\begin{lemma}\label{resmatestilm}
With Assumption \ref{akassumps}, it holds $$||\mathcal{C}_{\alpha}^{-1}\mathcal{R}||_2\leq \frac{{\max\limits_{1\leq i\leq M}}\sqrt{\left\|R_i^{{\top}}\right\|_{\infty}\|R_i\|_{\infty}}}{\hat{c}}$$ for $|\alpha|\in(0,1]$.
\end{lemma}
\begin{proof}
By \eqref{calphablockdiagform} and \eqref{rmatblockdiagform}, we know that
\begin{equation*}
||\mathcal{C}_{\alpha}^{-1}\mathcal{R}||_2=\max\limits_{1\leq i\leq M}||C_{\alpha,i}^{-1}R_i||_2\leq \max\limits_{1\leq i\leq M}||C_{\alpha,i}^{-1}||_2||R_i||_2.
\end{equation*}
By \eqref{lambda0idomneq}, we see that
\begin{equation*}
{\mathcal{D}(C_{\alpha,i})\geq |\lambda_{0,i}|-\sum\limits_{k=1}^{N-1}|\lambda_{k,i}|\geq \hat{c}>0.}
\end{equation*}
Hence, $C_{\alpha,i}$ is a strictly diagonally dominant matrix for each $i$.  Then, Lemma \ref{inftynormestilem} implies that
\begin{equation*}
||C_{\alpha,i}^{-1}||_{\infty}\leq \frac{1}{\hat{c}}.
\end{equation*}
Moreover, since $C_{\alpha,i}^{-1}$ is an $\alpha$-circulant matrix, it is also a Toeplitz matrix. Hence, it satisfies the following well-known property:
{\begin{equation*}
||(C_{\alpha,i}^{-1})^{{\top}}||_{\infty}=||C_{\alpha,i}^{-1}||_{1}\leq \frac{1}{\hat{c}}.
\end{equation*}}
Then,
\begin{eqnarray*}
||C_{\alpha,i}^{-1}||_2=\sqrt{\lambda_{\max}(C_{\alpha,i}^{-1}(C_{\alpha,i}^{-1})^{{\top}})}&=&	\sqrt{\rho(C_{\alpha,i}^{-1}(C_{\alpha,i}^{-1})^{{\top}})}\\
&\leq& \sqrt{||C_{\alpha,i}^{-1}(C_{\alpha,i}^{-1})^{{\top}}||_{\infty}}\\
&\leq& \sqrt{||C_{\alpha,i}^{-1}||_{\infty}||(C_{\alpha,i}^{-1})^{{\top}}||_{\infty}}\\
&=&||C_{\alpha,i}^{-1}||_{\infty}\leq \frac{1}{\hat{c}}.
\end{eqnarray*}
As $R_i$ is also a Toeplitz matrix, we have
{\begin{equation}\label{eqn:T_2norm}
\begin{aligned}
\|R_i\|_2=\sqrt{\lambda_{\max }\left(R_i^{{\top}} R_i\right)} \leq \sqrt{\left\|R_i^{{\top}} R_i\right\|_{\infty}} &\leq \sqrt{\left\|R_i^{{\top}}\right\|_{\infty}\|R_i\|_{\infty}},
\end{aligned} 
\end{equation}
for each $i$. }
Therefore,
\begin{equation*}
||\mathcal{C}_{\alpha}^{-1}\mathcal{R}||_2\leq \max\limits_{1\leq i\leq M}||C_{\alpha,i}^{-1}||_2||R_i||_2\leq  \frac{\max\limits_{1\leq i\leq M}\sqrt{\left\|R_i^{{\top}}\right\|_{\infty}\|R_i\|_{\infty}}}{\hat{c}}.
\end{equation*}
The proof is complete.
\end{proof}

\begin{theorem}\label{mainthm2}
With Assumption \ref{akassumps}, for any $\delta\in(0,1)$, take $|\alpha|\in(0, {b}_{\delta}]$, where $ {b}_{\delta}$ is given by
	\begin{equation*}
	{b}_{\delta}=\min\left\{1,\frac{\delta\hat{c}}{\max\limits_{1\leq i\leq M}\sqrt{\left\|R_i^{{\top}}\right\|_{\infty}\|R_i\|_{\infty}}}\right\}.
	\end{equation*}
	Then, the residuals of the iterates generated by applying GMRES to solve the preconditioned system \eqref{precsystem} satisfy
	\begin{equation*}
		||{\bf r}_k||_2\leq\left(\frac{2\sqrt{\delta}}{1+\delta}\right)^{k}||{\bf r}_0||_2,
	\end{equation*}
	where ${\bf r}_k=\mathcal{C}_{\alpha}^{-1}{\bf f}-\mathcal{C}_{\alpha}^{-1}\mathcal{A}{\bf u}_k$ with ${\bf u}_k~(k\geq 1)$ being the approximate solution at the $k$th GMRES iteration and ${\bf u}_0$ being an arbitrary initial guess.
\end{theorem}
\begin{proof}
Since $|\alpha|\in(0, {b}_{\delta}]\subset(0,1]$, $\mathcal{C}_{\alpha}^{-1}$ exists.
Then, Lemmas \ref{resmatestilm} and \ref{mainlm} imply that
\begin{align*}
|\alpha|||\mathcal{C}_{\alpha}^{-1}\mathcal{R}||_2\leq \left(\frac{\delta\hat{c}}{\max\limits_{1\leq i\leq M}\sqrt{\left\|R_i^{{\top}}\right\|_{\infty}\|R_i\|_{\infty}}}\right)\left(\frac{\max\limits_{1\leq i\leq M}\sqrt{\left\|R_i^{{\top}}\right\|_{\infty}\|R_i\|_{\infty}}}{\hat{c}}\right)=\delta<1.
\end{align*}
Hence, Lemma \ref{mainlm} implies that
	\begin{equation*}
	||{\bf r}_k||_2\leq \left(\frac{2\sqrt{\delta}}{1+\delta}\right)^{k}||{\bf r}_0||_2.
\end{equation*}
The proof is complete.
\end{proof}

Theorem \ref{mainthm2} provides an explicit criterion for selecting the circulant
parameter \(\alpha\). This shows that the admissible range of \(\alpha\) is determined by the
uniform lower bound \(\hat c\) in Assumption \ref{akassumps}(iii), the size of
the matrices \(R_i\), and the prescribed parameter \(\delta\). The following subsection shows that these abstract assumptions are satisfied
by the time-fractional diffusion equation discretized by the L1 scheme in time
and finite differences in space. In that case, the mass matrix is simply
\(M_m=I_m\), the stiffness matrix is \(K_m=-\Delta_h\), and
\[
	A_0=\tau^{-\gamma}l_0^\gamma I_m+(-\Delta_h),
	\qquad
	A_k=\tau^{-\gamma}l_k^\gamma I_m,\quad k\geq 1.
\]
Hence the blocks are Hermitian and mutually commuting. Moreover, the
properties of the L1 coefficients, together with the positive definiteness of
\(-\Delta_h\), provide the lower bound required in Assumption
\ref{akassumps}(iii). In this concrete setting, the preceding bound for
\(b_\delta\) can be further specified, thereby yielding an explicit dependence
of the admissible choice of \(\alpha\) on the time-step size \(\tau\).
Therefore, the estimate in Theorem \ref{mainthm2} applies directly to
the time-fractional diffusion problem studied next.

\subsection{Applications to solving time-fractional diffusion equations}
As an application, we consider the
following nonlocal evolutionary PDE
with a weakly singular kernel:
\begin{equation}\label{timefractional}
\begin{small}
\left\{
\begin{aligned}
&\frac{1}{\Gamma(1-\gamma)} \int_{0}^{t} \frac{\partial u(\boldsymbol{x},s)}{\partial s} (t-s)^{-\gamma} ds = \Delta u(\boldsymbol{x},t)+f(\boldsymbol{x},t),~~\boldsymbol{x}\in\Omega\subset \mathbb{R}^d,~~t\in(0,T],\\
&u(\boldsymbol{x},t)=0, \quad \boldsymbol{x}\in\partial\Omega,~~t\in(0,T],\\
&u(\boldsymbol{x},0)={u_0(x)},~\boldsymbol{x}\in\Omega,
\end{aligned}
\right.
\end{small}
\end{equation}
    where $\Gamma(\cdot)$ is the Gamma function, $0<\gamma<1$ is the fractional order of the temporal operator, $f$ and $u_0$ are both given functions; $\Omega=\prod_{i=1}^d\left(\check{a}_i, \hat{a}_i\right)$ and $\partial\Omega$ denotes its boundary; $\boldsymbol{x}=\left(x_1, x_2, \ldots, x_d\right)$ is a point in $\mathbb{R}^d$.

The temporal discretization has the following form with the L1 scheme:
\begin{eqnarray*}
   && \frac{1}{\Gamma(1-\gamma)} \int_{0}^{n\tau} \frac{\partial u(\boldsymbol{x},s)}{\partial s} (t-s)^{-\gamma} ds\\ &\approx& \frac{1}{\tau^{\gamma}} \sum_{k=1}^{n} l_{n-k}^{\gamma} u(\boldsymbol{x},{k\tau}) + {l^{(n,\gamma)}} u_{0} (\boldsymbol{x}),~\boldsymbol{x}\in\Omega,~n=1,2,...,N,
\end{eqnarray*}
where
\begin{equation*}\label{l_k_timefractional}
l_k^{\gamma} =
\left\{
\begin{aligned}
&[\Gamma(2-\gamma)]^{-1}, \qquad k=0,\\
&[\Gamma(2-\gamma)]^{-1} [(k+1)^{1-\gamma}-2k^{1-\gamma}+(k-1)^{1-\gamma}], \qquad 1\leq k \leq N-1,
\end{aligned}
\right.
\end{equation*}
\begin{equation*}
l^{(k,\gamma)} = [(k-1)^{1-\gamma} - k^{1-\gamma}][\tau^{\gamma}\Gamma(2-\gamma)]^{-1}, \qquad 1\leq k\leq N.
\end{equation*}
{With a uniform spatial discretization of step size \( h_i = \frac{\hat{a}_i - \check{a}_i}{m_i + 1} \) for \( i = 1, \dots, d \), where \( m_i \) denotes the number of interior grid points in the \( i \)-th spatial direction and \( M = \prod_{i=1}^d m_i \), the L1 scheme is applied for the temporal discretization. This yields the following all-at-once linear system for the discretization of problem \eqref{timefractional}:}
\begin{equation}\label{allatonce_timefractional}
    \mathcal{A}\mathbf{u} := (B_{N}^{\gamma} \otimes {I}_{M} + {I}_{N} \otimes (-\Delta_{h}))\mathbf{u} = \mathbf{f}
\end{equation}
where $\mathbf{u} = (\mathbf{u}_{1};\mathbf{u}_{2};\dots;\mathbf{u}_{N})$, $\mathbf{f} = (\mathbf{f}_{1};\mathbf{f}_{2};\dots;\mathbf{f}_{N}) - \mathbf{v}_{\gamma}\otimes \mathbf{u}_{0}$, $\mathbf{v}_{\gamma} = (l^{(1,\gamma)},l^{(2,\gamma)}, ..., l^{(N,\gamma)})^{\top}$. 
The lower triangular Toeplitz matrix $B_{N}^{\gamma} \in \mathbb{R}^{N\times N}$ denotes the temporal discretization matrix, namely,
\begin{equation*}
B_{N}^{\gamma} := \frac{1}{\tau^{\gamma}}
\begin{bmatrix}
    l_{0}^{\gamma}&&&&\\
    l_{1}^{\gamma}&l_{0}^{\gamma}&&&\\
    \vdots&\ddots&\ddots&&\\
    l_{N-2}^{\gamma}&\cdots&\ddots&\ddots&\\
    l_{N-1}^{\gamma}&l_{N-2}^{\gamma}&\cdots&l_{1}^{\gamma}&l_{0}^{\gamma}
\end{bmatrix}.
\end{equation*}

Since the all-at-once system in \eqref{allatonce_timefractional} is clearly a block Toeplitz system, one can define the block $\alpha$-circulant preconditioner $\mathcal{C}_{\alpha}$ for $\mathcal{A}$. Now, we briefly discuss how to compute the matrix-vector product $\mathcal{C}_{\alpha}^{-1}\mathbf{v}$ for a given vector $\mathbf{v}$, which is required at each GMRES iteration. 

Recalling that $\alpha$-circulant matrices are diagonalizable by the product of a diagonal matrix and a discrete Fourier matrix $\mathbb{F}_{N} =\frac{1}{\sqrt{N}}[\theta_{N}^{(i-1)(j-1)}]_{i,j=1}^{N}\in \mathbb{C}^{N\times N}$ with $\theta_{N} = \exp{(\frac{2\pi \mathbf{i}}{N})}$, we can represent the $\alpha$-circulant matrix $C^{\gamma}_{\alpha,N}$ derived from $B_{N}^{\gamma}$, namely,
\begin{equation*}
C^{\gamma}_{\alpha,N} := \frac{1}{\tau^{\gamma}}
\begin{bmatrix}
    l_{0}^{\gamma}&\alpha l_{N-1}^{\gamma}&\dots&\alpha l_{2}^{\gamma}&\alpha l_{1}^{\gamma}\\
    l_{1}^{\gamma}&l_{0}^{\gamma}&\alpha l_{N-1}^{\gamma}&\dots&\alpha l_{2}^{\gamma}\\
    \vdots&\ddots&\ddots&\ddots&\vdots\\
    l_{N-2}^{\gamma}&\cdots&\ddots&\ddots&\alpha l_{N-1}^{\gamma}\\
    l_{N-1}^{\gamma}&l_{N-2}^{\gamma}&\cdots&l_{1}^{\gamma}&l_{0}^{\gamma}
\end{bmatrix}
\end{equation*}
using the diagonalization $C^{\gamma}_{\alpha,N}=D_{\alpha}^{-1} \mathbb{F}_{N} \Lambda_{\alpha,N} \mathbb{F}_{N}^{*} D_{\alpha}$, where $D_{\alpha}={\rm diag} (\alpha^{\frac{i-1}{N}})_{i=1}^{N}$. Note that $\Lambda_{\alpha,N}$ is a diagonal matrix. Hence, we can decompose $\mathcal{C}_{\alpha}$ as follows:
\begin{eqnarray}\label{eqn:pre}
\mathcal{C}_{\alpha}=
\mathcal{U}
\left( \Lambda_{\alpha,N} \otimes I_{M} + I_{N} \otimes (-\Delta_{h})\right)
\mathcal{U}^{-1},
\end{eqnarray}
where \(\mathcal{U}=D_{\alpha}^{-1}\mathbb{F}_{N}\otimes I_{M}\) and
\(\Lambda_{\alpha,N}=\operatorname{diag}(\lambda_{k}^{(\alpha)})_{k=0}^{N-1}\), with
\[
\lambda_{k}^{(\alpha)}
=
\frac{1}{\tau^{\gamma}}
\sum_{j=0}^{N-1} l_j^\gamma
\left(\alpha^{\frac{1}{N}}\theta_N^{-k}\right)^j,
\qquad k=0,\ldots,N-1.
\] Then, the corresponding preconditioned system is
\begin{equation}\label{eqn:pred_system}
    \mathcal{C}_{\alpha}^{-1} \mathcal{A}\mathbf{u} = \mathcal{C}_{\alpha}^{-1} \mathbf{f}.
\end{equation}

Therefore, the computation of $\mathbf{w} = \mathcal{C}_{\alpha}^{-1}\mathbf{v}$ can be implemented by the following three steps.

\begin{enumerate}[1.]
\item $\textrm{Compute}~\widehat{\mathbf{v}} = \mathcal{U}^{-1}\mathbf{v}$,
\item $\textrm{Compute}$
\begin{eqnarray*}
    \widetilde{\mathbf{v}} = \left( \Lambda_{\alpha,N} \otimes I_{M} +  I_{N} \otimes (-\Delta_{h}) \right)^{-1}\widehat{\mathbf{v}},
\end{eqnarray*}
\item $\textrm{Compute}~\mathbf{w} = \mathcal{U}\widetilde{\mathbf{v}}$.
\end{enumerate}

Both Steps 1 and 3 can be computed by fast Fourier transforms (FFTs) in $\mathcal{O}(MN\log{N})$. In Step 2, the shifted Laplacian systems can be efficiently solved for instance by using the multigrid method. A detailed description of this highly effective implementation can be found in \cite{linlung2016} for example. The computations in Steps 1 - 3 utilize MATLAB's built-in function $\texttt{fft}$ for the FFT. Similar procedures are applied in the remaining numerical examples in Section \ref{sec:numerical}.

Following the
framework developed above, it is straightforward to verify that $A_{0} = \tau^{-\gamma} l_0^{\gamma} {I}_{M}+ (-\Delta_{h})$ and $A_{k} = \tau^{-\gamma} l_{k}^{\gamma} {I}_{M}.$ Then, $\mathcal{A}$ and $\mathcal{C}_{\alpha}$ can be represented as
\begin{align}
&	\mathcal{A}  ={I}_N \otimes \left(\tau^{-\gamma} l_0^{\gamma} {I}_{M}+ (-\Delta_{h})\right)+\sum_{k=1}^{N-1} H_0^{(k)} \otimes \tau^{-\gamma} l_{k}^{\gamma} {I}_{M} \label{ap:atensorform},\\
&\mathcal{C}_{\alpha}={I}_N \otimes \left(\tau^{-\gamma} l_0^{\gamma} {I}_{M}+ (-\Delta_{h})\right) + \sum_{k=1}^{N-1} H_{\alpha}^{(k)} \otimes \tau^{-\gamma} l_{k}^{\gamma} {I}_{M}.\label{ap:calphatensorform}
\end{align}
Then, there exists a unitary matrix $ U\in\mathbb{C}^{M\times M}$ such that 
\begin{equation*}
	A_{k}=U\Lambda_k U^{*},\quad \Lambda_k={\rm diag}(\lambda_{k,i})_{i=1}^{M}\in\mathbb{C}^{M\times M},\quad k=0,1,...,N-1.
\end{equation*}
Therefore,
\begin{align}
&	\mathcal{C}_{\alpha}=({I}_N\otimes U)\Pi{\rm blockdiag}({C}_{\alpha, i})_{i=1}^{M}\Pi^{{\top}}({I}_N\otimes U)^{*},\label{calphablockdiagform_appl}
\end{align}
where ${C}_{\alpha, i}$ is defined in \eqref{def:C_ai}.
Similarly, one can show that
\begin{equation}\label{rmatblockdiagform_appl}
\mathcal{R}=({I}_N\otimes U)\Pi{\rm blockdiag}(R_{i})_{i=1}^{M}\Pi^{{\top}}({I}_N\otimes U)^{*},
\end{equation}
where $R_{ i}$ is defined in \eqref{def:R_i}.

Before proving the invertibility of $\mathcal{A}$ and $\mathcal{C}_{\alpha}$, we first introduce several lemmas.
 \begin{lemma}\textnormal{(see \cite{lin2018separable})} \label{lemma:coe_property}
For any $\gamma \in(0,1)$, it holds
\begin{itemize}
\item[(i)] $l_0^{\gamma}>0$ and $l_k^{\gamma}<0, \quad k \geq 1$;
\item[(ii)] for any $N \geq 1, l_0^{\gamma}-\sum_{k=1}^{N-1}\left|l_k^{\gamma}\right|>\frac{c_\gamma}{\left(N-\frac{1}{2}\right)^\gamma}>\frac{c_\gamma}{N^\gamma}>0$, where $c_\gamma=\frac{(1-\gamma)}{\Gamma(2-\gamma)}$.
\end{itemize}
\end{lemma}
\begin{lemma}\textnormal{(see \cite{golub2013matrix})} \label{lemma:lap_eig}
There exists a positive constant $c_\Delta>0$ independent of the mesh size {$h$} such that $(-\Delta_{h}) \succeq c_\Delta {I}$. 
\end{lemma}

{It follows from this lemma that $-\Delta_{h}$ is symmetric positive definite and $\lambda(-\Delta_{h}) \ge c_\Delta > 0.$} Obviously, our application satisfies Assumption \ref{akassumps}(i)--(ii). 

\begin{lemma}\label{lemma:inv_A_P}
For any positive integers $M, N$, any $\gamma \in(0,1)$, it holds
\begin{itemize}
\item[(i)]$\mathcal{A}$ is invertible;
\item [(ii)] $\mathcal{C}_\alpha$ is invertible for any ${|\alpha|} \in(0,1]$.
\end{itemize}
\end{lemma}
\begin{proof}
 Since $\mathcal{A}$ is a block lower triangular matrix, proving its invertibility is equivalent to proving the invertibility of {all} its block diagonal. Indeed, from Lemma \ref{lemma:coe_property} and Lemma \ref{lemma:lap_eig}, we see that $\tau^{-\gamma} l_0^{\gamma} {I}_{M N}+{I}_N \otimes (-\Delta_{h})$ is strictly diagonally dominant and thus invertible, which proves (i).

Showing the invertibility of $\mathcal{C}_\alpha$ is equivalent to showing the invertibility of ${C}_{\alpha, i}$ for all {$1 \leq i \leq M$}. 
By \eqref{def:C_ai} and \cite[Lemma 3.1]{lin2018separable}, we see that
\begin{equation}\label{eqn:c_hat}
\begin{aligned}
    |\lambda_{0,i}|-\sum\limits_{k=1}^{N-1}|\lambda_{k,i}|&\geq \tau^{-\gamma} \left(l_0^{\gamma} - {\sum_{k=1}^{N-1}\left|l_{k}^{\gamma}\right|}\right)+ \lambda_{\min }(-\Delta_{h})\\
&>{\frac{1-\gamma}{T^\gamma\Gamma(2-\gamma)}+ c_\Delta =:\hat{c}>0},\quad i=1,2,...,M.
\end{aligned}
\end{equation}
Therefore, for $\gamma\in(0,1)$, $C_{\alpha,i}$ is strictly diagonally dominant, which guarantees the invertibility of preconditioner $\mathcal{C}_{\alpha}$ for ${|\alpha|}\in(0,1]$, which completes the proof.
\end{proof}

It follows directly from \eqref{allatonce_timefractional} and the preceding lemmas that Assumptions \ref{akassumps}(i)–(iii) hold. In particular, Assumption \ref{akassumps} (iii) can be derived from Weyl's inequality.

{\begin{lemma}\label{lemma:resmatestilm_appl}
For ${|\alpha|}\in(0,1]$, it holds $||\mathcal{C}_{\alpha}^{-1}\mathcal{R}||_2\leq \frac{l_0^{\gamma}}{\tau^{\gamma}\hat{c}}$, where $\hat{c}$ is defined in \eqref{eqn:c_hat}.
\end{lemma}
\begin{proof}
As can be seen from the previous discussion, Assumptions \ref{akassumps} (i)–(iii) hold. As $R_i$ in \eqref{def:R_i} is also a Toeplitz matrix, by \cite[Lemma 3.1]{lin2018separable}, we have
{
\begin{equation}\label{eqn:T_2norm}
\begin{aligned}
\|R_i\|_2=\sqrt{\lambda_{\max }\left(R_i^{{\top}} R_i\right)} \leq \sqrt{\left\|R_i^{{\top}} R_i\right\|_{\infty}} &\leq \sqrt{\left\|R_i^{{\top}}\right\|_{\infty}\|R_i\|_{\infty}} \\
&\leq \frac{1}{\tau^{\gamma}} \sum_{k=1}^{N-1}\left|l_k^{\gamma}\right|
<\tau^{-\gamma} l_0^{\gamma},
\end{aligned} 
\end{equation}
for each $i$.} In view of Lemma \ref{resmatestilm} and \eqref{eqn:c_hat}, we can derive
\begin{equation*}
||\mathcal{C}_{\alpha}^{-1}\mathcal{R}||_2\leq \max\limits_{1\leq i\leq M}||C_{\alpha,i}^{-1}||_2||R_i||_2\leq \frac{\max\limits_{1\leq i\leq M}\sqrt{\left\|R_i^{{\top}}\right\|_{\infty}\|R_i\|_{\infty}}}{\hat{c}}
< \frac{l_0^{\gamma}}{\tau^{\gamma}\hat{c}}.
\end{equation*}
The proof is complete.
\end{proof}
\begin{theorem}\label{mainthm_appl}
For any $\delta\in(0,1)$, take $|\alpha|\in(0, {c}_{\delta}]$, where $ {c}_{\delta}$ is given by
	\begin{equation*}
	{c}_{\delta}=\min\left\{1,\frac{\delta\tau^{\gamma}\hat{c}}{
    l_0^{\gamma}}\right\}
	\end{equation*}
    with $\hat{c}$ defined in \eqref{eqn:c_hat}. Then, the residuals of the iterates generated by applying GMRES to solve the preconditioned system \eqref{eqn:pred_system} satisfy
	\begin{equation*}
		||{\bf r}_k||_2\leq\left(\frac{2\sqrt{\delta}}{1+\delta}\right)^{k}||{\bf r}_0||_2,
	\end{equation*}
	where ${\bf r}_k=\mathcal{C}_{\alpha}^{-1}{\bf f}-\mathcal{C}_{\alpha}^{-1}\mathcal{A}{\bf u}_k$ with ${\bf u}_k~(k\geq 1)$ being the approximate solution at the $k$th GMRES iteration and ${\bf u}_0$ being an arbitrary initial guess.
\end{theorem}
\begin{proof}
Since $|\alpha|\in(0, {c}_{\delta}]\subset(0,1]$, $\mathcal{C}_{\alpha}^{-1}$ exists.
Then, Lemmas \ref{mainlm} and \ref{lemma:resmatestilm_appl} imply that
\begin{align*}
|\alpha|||\mathcal{C}_{\alpha}^{-1}\mathcal{R}||_2\leq \left(\frac{\delta\tau^{\gamma}\hat{c}}{l_0^{\gamma}}\right)\left(\frac{l_0^{\gamma}}{\tau^{\gamma}\hat{c}}\right)=\delta<1.
\end{align*}
Hence, Lemma \ref{mainlm} implies that
	\begin{equation*}
	||{\bf r}_k||_2\leq \left(\frac{2\sqrt{\delta}}{1+\delta}\right)^{k}||{\bf r}_0||_2.
\end{equation*}
The proof is complete.
\end{proof}}
\begin{remark}
 Theorem \ref{mainthm_appl} shows that GMRES for the preconditioned system \eqref{eqn:pred_system} has a linear convergence rate independent of system size whenever $0<\alpha \leq {c}_{\delta}$. In fact, as illustrated by numerical results in Section \ref{sec:numerical}, taking $\alpha=\mathcal{O}(\tau^\gamma)$ in Example \ref{ex:example1} already leads to fast convergence of GMRES.

\end{remark}

\section{Estimating $\alpha$ when the blocks $A_k$ are non-Hermitian}
The convergence result obtained above depends on the Hermitian assumption on
the coefficient matrices \(A_k\). This section relaxes that assumption and
derives admissible bounds for the parameter \(\alpha\) that ensure
matrix-size-independent convergence of the preconditioned GMRES solver in the
non-Hermitian setting.

\begin{lemma}\label{invmatnormestilm}
	Suppose  $\mathcal{H}({B})\succ{\bf O}$ for a square matrix ${B}$. Then,  ${B}$ is invertible and
	\begin{equation*}
		||{B}^{-1}||_2\leq \frac{1}{\lambda_{\min}(\mathcal{H}({B}))}.
	\end{equation*}
\end{lemma}
\begin{proof}
	Let $(\mu,{\bf w})$ be an arbitrary eigenpair of ${B}$ such that ${B}{\bf w}=\mu{\bf w}$. Then,
	\begin{equation*}
		\mu=\frac{{\bf w}^{*}{B}{\bf w}}{||{\bf w}||_2^2}.
	\end{equation*}
	Hence,
	\begin{equation*}
		\Re(\mu)=\frac{{\bf w}^{*}\mathcal{H}({B}){\bf w}}{||{\bf w}||_2^2}>0,
	\end{equation*}
	where $\Re(\mu)$ denotes the real part of $\mu$. This implies $\mu\neq 0$. Hence, each eigenvalue of ${B}$ is nonzero, implying that ${B}$ is invertible.
	
	Let $\langle\cdot,\cdot\rangle$ be the standard inner product {on the complex Euclidean space}. Then, 
	\begin{align*}
		\langle{\bf z},\mathcal{H}({B}){\bf z}\rangle=\frac{1}{2}(\langle{\bf z},{B}{\bf z}\rangle+\langle{\bf z},{B}^{*}{\bf z}\rangle)&\leq \frac{1}{2}(|\langle{\bf z},{B}{\bf z}\rangle|+|\langle{\bf z},{B}^{*}{\bf z}\rangle|)\\
		&=|\langle{\bf z},{B}{\bf z}\rangle|\leq \sqrt{\langle{\bf z},{\bf z}\rangle}\sqrt{\langle{B}{\bf z},{B}{\bf z}\rangle}.
	\end{align*}
	Let ${\bf z}_0$ be the eigenvector of ${B}^{*}{B}$ corresponding to $\lambda_{\min}({B}^{*}{B})$ such that $||{\bf z}_0||_2=1$. Then, $||{B}^{-1}||_2=\frac{1}{\sqrt{\lambda_{\min}({B}^{*}{B})}}$. On one hand, the inequality above implies that 
	\begin{equation*}
		\langle{\bf z}_0,\mathcal{H}({B}){\bf z}_0\rangle\leq \sqrt{\langle{\bf z}_0,{\bf z}_0\rangle}\sqrt{\langle{B}{\bf z}_0,{B}{\bf z}_0\rangle}=\sqrt{\lambda_{\min}({B}^{*}{B})}.
	\end{equation*}
	On the other hand,
	\begin{equation*}
		0<\lambda_{\min}(\mathcal{H}({B}))=\min\limits_{||{\bf z}||_2=1}\langle{\bf z},\mathcal{H}({B}){\bf z}\rangle\leq \langle{\bf z}_0,\mathcal{H}({B}){\bf z}_0\rangle\leq \sqrt{\lambda_{\min}({B}^{*}{B})}.
	\end{equation*}
	Therefore,
	\begin{equation*}
		||{B}^{-1}||_2=\frac{1}{\sqrt{\lambda_{\min}({B}^{*}{B})}}\leq \frac{1}{\lambda_{\min}(\mathcal{H}({B}))}.
	\end{equation*}
    The proof is complete.
\end{proof}

\begin{theorem}\label{nonsymmetricblockthm}
    Assume $\mathcal{H}(\mathcal{A})\succ {\bf O}$. For any $\delta\in(0,1)$, take
    \begin{equation*}
        |\alpha|\in(0,\eta_{\delta}],
    \end{equation*}
    where $\eta_{\delta}:=\frac{\delta \mu_0}{(1+\delta)\mu_1}$ with $\mu_0$ $($$\mu_1$, resp.$)$ being arbitrary positive lower  bound $($upper, resp.$)$ for $\lambda_{\min}(\mathcal{H}(\mathcal{A}))$ $($$||\mathcal{R}||_2$, resp.$)$. Then, the residuals of the iterates generated by applying GMRES to solve the preconditioned system \eqref{precsystem} satisfy
	\begin{equation*}
		||{\bf r}_k||_2\leq\left(\frac{2\sqrt{\delta}}{1+\delta}\right)^{k}||{\bf r}_0||_2,
	\end{equation*}
	where ${\bf r}_k=\mathcal{C}_{\alpha}^{-1}{\bf f}-\mathcal{C}_{\alpha}^{-1}\mathcal{A}{\bf u}_k$ with ${\bf u}_k~(k\geq 1)$ being the approximate solution at the $k$th GMRES iteration and ${\bf u}_0$ being an arbitrary initial guess.
\end{theorem}
\begin{proof}
Recall that $\mathcal{C}_{\alpha}=\mathcal{A}+\alpha\mathcal{R}$. Therefore, $\mathcal{H}(\mathcal{C}_{\alpha}) = \mathcal{H}(\mathcal{A}) + \alpha \mathcal{H}(\mathcal{R})$. Then we have
\begin{equation*}
    \lambda_{\min}(\mathcal{H}(\mathcal{C}_{\alpha}))\geq\lambda_{\min}(\mathcal{H}(\mathcal{A}))-|\alpha| ||\mathcal{R}||_2\geq \mu_0-\eta_{\delta}\mu_1=\mu_0\left[1-\frac{\delta}{1+\delta}\right]=\frac{\mu_0}{1+\delta}>0.
\end{equation*}
Then, Lemma \ref{invmatnormestilm} implies that
\begin{equation*}
||\mathcal{C}_{\alpha}^{-1}||_2\leq \frac{1}{\lambda_{\min}(\mathcal{H}(\mathcal{C}_{\alpha}))}\leq \frac{1+\delta}{\mu_0}.
\end{equation*}
Therefore,
\begin{equation*}
    |\alpha|||\mathcal{C}_{\alpha}^{-1}\mathcal{R}||_2\leq  |\alpha|||\mathcal{C}_{\alpha}^{-1}||_2||\mathcal{R}||_2\leq \frac{\eta_{\delta}(1+\delta)\mu_1}{\mu_0}=\delta<1,
\end{equation*}
which together with Lemma \ref{mainlm} completes the proof.
\end{proof}

Theorem \ref{nonsymmetricblockthm} shows that the block
\(\alpha\)-circulant preconditioner remains effective even when the blocks
\(A_k\) are nonsymmetric, provided that the Hermitian part of the full matrix
\(\mathcal{A}\) is positive definite. The admissible range of \(\alpha\) is
controlled only by a lower bound for
\(\lambda_{\min}(\mathcal{H}(\mathcal{A}))\) and an upper bound for
\(\|\mathcal{R}\|_2\).

In the next subsection, we verify these two quantities for the all-at-once
linear system arising from an evolutionary advection-diffusion equation. Since
the upwind discretization of the advection term produces nonsymmetric spatial
blocks, this model provides a natural application of
Theorem \ref{nonsymmetricblockthm}.

\subsection{Applications to solving evolutionary advection-diffusion equations}
Consider the following evolutionary advection-diffusion equation (ADE):
\begin{equation}\label{ADE_appl}
\begin{small}
\left\{
\begin{aligned} %
&\frac{\partial u}{\partial t} = \epsilon \Delta u - \mathbf{b} \cdot \nabla u + f(\boldsymbol{x},t),~~(\boldsymbol{x},t)\in\Omega\times(0,T],\\
&u(\boldsymbol{x},t)=\phi(\boldsymbol{x},t), \quad \boldsymbol{x}\in\partial\Omega,~~t\in(0,T],\\
&u(\boldsymbol{x},0)=u_{0}(\boldsymbol{x}),~\boldsymbol{x}\in \bar{\Omega},
\end{aligned}
\right.
\end{small}
\end{equation}
where $\bar{\Omega} = \prod_{i=1}^{d} [\check{a_{i}}, \hat{a_{i}}], \Omega = \prod_{i=1}^{d} (\check{a_{i}}, \hat{a_{i}}) \subset \mathbb{R}^{d}, \partial\Omega = \bar{\Omega}\backslash\Omega, \epsilon>0$, and $\mathbf{b} = (b_1,b_2,\dots,b_d) \in \mathbb{R}^{d}$ are given constants. $\phi, u_{0}$ and $f$ are given functions.

For a positive integer $N$, denote $\tau = T/N$, $t_{n} = n\tau$, for $n=0,1,...,N$. For  $i=1,...,d$, denote $h_{i} = \frac{( \hat{a}_i- \check{a}_i)}{(M_{i} + 1)}$, {$\mathbb{I}_{i} = \{1,2,...,M_{i}\}$, $\hat{\mathbb{I}}_{i} = \{0,1,...,M_{i}+1$\},} $\mathbb{K} = \mathbb{I}_{1} \times \mathbb{I}_{2} \times \cdots\times \mathbb{I}_{d}, \hat{\mathbb{K}} = \hat{\mathbb{I}}_{1} \times \hat{\mathbb{I}}_{2} \times \cdots \hat{\mathbb{I}}_{d}, \partial\mathbb{K} = \hat{\mathbb{K}}\backslash\mathbb{K}$. For a multi-index $J = (j_1,j_2,...,j_d)\in \hat{\mathbb{K}}$, denote $\boldsymbol{x}_{J} = (x_{1,j_{1}}, x_{2,j_{2}}, ..., x_{d,j_{d}})$. Denote $\mathcal{G} = \{\boldsymbol{x}_{J} | J \in \mathbb{K} \}$. For $J=(j_1,j_2,...,j_d)\in \mathbb{K}$ and $i=1,2,...,d$, denote $J_{i}^{+} = (j_{1}, j_{2}, ..., j_{i-1}, j_{i}+1, j_{i+1}, ..., j_{d-1},j_{d})$, $J_{i}^{-} = (j_{1}, j_{2}, ..., j_{i-1}, j_{i}-1, j_{i+1}, ..., j_{d-1},j_{d})$.

Following \cite{LinNgWathen2021}, we apply a central difference and an upwind scheme to discretize $\Delta u$ and $\mathbf{b} \cdot \nabla u$, respectively. In addition, the backward difference is used to discretize $\frac{\partial u}{\partial t}$ in (\ref{ADE_appl}). The discrete linear system corresponding to (\ref{ADE_appl}) is given as follows:
{\begin{equation}\label{system_ADE_appl}
    \mathcal{A}\mathbf{u} = \mathbf{f}
\end{equation} 
where
\begin{align*}
    &\mathcal{A} = \frac{1}{\tau}K_{N} \otimes {{I}_{M}} + {{I}_{N}} \otimes \left(\sum_{i=1}^{d} (\gamma_{i} \tilde{{A}}_{i} + \beta_{i}^{-} \tilde{K}_{i} + \beta_{i}^{+} \tilde{K}_{i}^{\top})\right), ~\gamma_{i} = \frac{\epsilon }{h_{i}^2}, ~\beta_{i}^{\pm} = \frac{ b_{i}[\text{sign}(b_{i})\mp 1]}{2h_{i}},\\
    &\mathbf{f} = \begin{bmatrix}
        \mathbf{f}_{1} + u_{0}(\mathcal{G})/\tau\\
        \mathbf{f}_{2}\\
        \vdots\\
        \mathbf{f}_{N}
    \end{bmatrix}, ~\mathbf{f}_{n} = f(\mathcal{G}, t_{n}) + \mathcal{V}\left(\left\{ \sum_{i=1}^{d} [(\gamma_{i} + \beta_{i}^{-}) \delta_{-,i}^{n}(J) + (\gamma_{i} + \beta_{i}^{+}) \delta_{+,i}^{n}(J)] | J\in\mathbb{K}\right\}\right),\\
    &\delta_{+,i}^{n} := \begin{cases} \phi(\boldsymbol{x}_{J_{i}^{+}}, t_{n}), & J_{i}^{+} \in \partial \mathbb{K} \\ 0, & J_{i}^{+} \not \in \partial \mathbb{K} \end{cases}, ~~ \delta_{-,i}^{n} := \begin{cases} \phi(\boldsymbol{x}_{J_{i}^{-}}, t_{n}), & J_{i}^{-} \in \partial \mathbb{K} \\ 0, & J_{i}^{-} \not \in \partial \mathbb{K} \end{cases},
\end{align*}}
and

{\begin{align*}
  &  K_{m} = \begin{bmatrix}
        1&&&&\\
        -1&1&&&\\
        &-1&1&&\\
        &&\ddots&\ddots&\\
        &&&-1&1
    \end{bmatrix}\in \mathbb{R}^{m\times m}, ~~ {A}_{m} = \begin{bmatrix}
        2&-1&&&\\
        -1&2&-1&&\\
        &\ddots&\ddots&\ddots&\\
        &&-1&2&-1\\
        &&&-1&2
    \end{bmatrix}\in \mathbb{R}^{m\times m},\\
    &\tilde{A}_i={I}_{M_i^{-}}\otimes{A}_{M_i}\otimes{I}_{M_i^{+}},\quad \tilde{ K}_i={I}_{M_i^{-}}\otimes{ K}_{M_i}\otimes{I}_{M_i^{+}},\notag\\
&{M}=\prod_{j=1}^{d}M_j,\quad M_1^{-}=M_d^{+}=1,\quad M_i^{-}=\prod_{j=1}^{i-1}M_j,\quad M_i^{+}=\prod_{j=i+1}^{d}M_j,\quad {i \in 2, \dots, (d-1).}
\end{align*}
$\mathcal{V}(\cdot)$ denotes a lexicographic ordering of entries; see \cite{LinNgWathen2021}.
The unknown vector $\mathbf{u}$ in (\ref{system_ADE_appl}) is as follows
\begin{equation*}
    \mathbf{u} = (\mathbf{u}_{1},\mathbf{u}_{2}, ...,\mathbf{u}_{N}), ~~ \mathbf{u}_{n} = \mathcal{V}(\{u_{J}^{n}|J\in \mathbb{K}\}),
\end{equation*}
with $u_{J}^{n}$ being an approximation to the value $u(\boldsymbol{x}_{J}, t_{n})$ of the unknown solution of the ADE {\eqref{ADE_appl}}. Clearly, the coefficient matrix ${\mathcal{A}}$ in \eqref{system_ADE_appl} is a BLTT matrix with nonsymmetric matrix blocks. It is well known that
\begin{equation*}
   \lambda_{\min}\left(2\mathcal{H}({ K}_m)\right)=\lambda_{\min}({A}_m)=4\sin^2\left(\frac{\pi}{2(m+1)}\right)\geq \frac{4}{(m+1)^2}. 
\end{equation*}
Then, it follows from 
\begin{equation*}
    \mathcal{H}({\mathcal{A}})=\frac{1}{\tau}\mathcal{H}({ K}_N)\otimes {I}_M+{I}_N\otimes \left(\sum_{i=1}^{d} [\gamma_{i} \tilde{{A}}_{i} + \frac{1}{2}(\beta_{i}^{-}+\beta_{i}^{+}) \tilde{{A}}_{i}]\right),
\end{equation*}
that
\begin{align}
   \lambda_{\min}(\mathcal{H}({\mathcal{A}})) &\geq \frac{2}{\tau(N+1)^2}+\sum\limits_{i=1}^{d}(\frac{4\gamma_i}{(M_i+1)^2}+\frac{2(\beta_{i}^{-}+\beta_{i}^{+})}{(M_i+1)^2})\notag\\
   &= \underbrace{\frac{2N}{T(N+1)^2}+\sum\limits_{i=1}^{d}(\frac{4\epsilon}{(\hat{a}_i-\check{a}_i)^2}+\frac{2|b_{i}|}{(\hat{a}_i-\check{a}_i)(M_i+1)}}_{=:c_{\tau,h,\epsilon}})>0.\label{lambdaminhtesti}
\end{align}
This implies Theorem \ref{nonsymmetricblockthm} is unconditionally applicable to the linear system \eqref{system_ADE_appl}, which gives a sufficient convergence guarantee of the block $\alpha$-circulant preconditioning technique for the BLTT system with nonsymmetric blocks.}

{\begin{theorem}\label{nonsymmetricblockthm_appl}
For any $\delta\in(0,1)$, take
    \begin{equation*}
        |\alpha|\in(0,\eta_{\delta}],
    \end{equation*}
    where $\eta_{\delta}:=\frac{\delta\tau c_{\tau,h,\epsilon}}{(1+\delta)}$. Then, the residuals of the iterates generated by applying GMRES to solve the preconditioned system satisfy
	\begin{equation*}
		||{\bf r}_k||_2\leq\left(\frac{2\sqrt{\delta}}{1+\delta}\right)^{k}||{\bf r}_0||_2,
	\end{equation*}
	where ${\bf r}_k=\mathcal{C}_{\alpha}^{-1}{\bf f}-\mathcal{C}_{\alpha}^{-1}\mathcal{A}{\bf u}_k$ with ${\bf u}_k~(k\geq 1)$ being the approximate solution at the $k$th GMRES iteration and ${\bf u}_0$ being an arbitrary initial guess.
\end{theorem}
\begin{proof}
Based on the preceding discussion, it follows from \eqref{lambdaminhtesti} that
\begin{equation*}
    \lambda_{\min}(\mathcal{H}({\mathcal{A}}))\geq c_{\tau,h,\epsilon}.
\end{equation*}
Moreover, we have
\begin{equation*}
    ||\mathcal{R}||_2=\left\|\frac{1}{\alpha}(\mathcal{A}-\mathcal{C}_{\alpha})\right\|_2= \frac{1}{\tau}.
\end{equation*}
Consequently, the asserted results follow directly from Theorem \ref{nonsymmetricblockthm}. The proof is complete.
\end{proof}
Theorem \ref{nonsymmetricblockthm_appl} shows that, for the advection-diffusion problem \eqref{system_ADE_appl}, it suffices to choose $$\alpha = \mathcal{O}(\tau(\tau+\epsilon+\sum\limits_{i=1}^{d}h_i))$$ in order to guarantee the mesh-independence convergence of the block $\alpha$-circulant preconditioner.}

\section{Numerical examples}\label{sec:numerical}
In this section, we perform a series of numerical experiments to demonstrate the effectiveness of the block $\alpha$-circulant preconditioner for various PDEs. All numerical experiments are carried out using MATLAB R2021a on a Dell R640 server with dual Xeon Gold 6246R 16-Core 3.4 GHz CPUs and 512 GB RAM running Ubuntu $20.04$ LTS.

The CPU time, measured in seconds, is recorded using MATLAB's built-in functions \texttt{tic} and \texttt{toc}. The GMRES solver is implemented using MATLAB's built-in function \texttt{gmres}. In all experiments, we use a zero initial guess and a stopping criterion based on the relative residual norm, with a tolerance of \(10^{-8}\), unless specified otherwise.

In the corresponding tables, the term `Iter' represents the number of iterations required by an iterative solver to achieve the specified accuracy for solving a linear system. The term `DoF' denotes the number of unknowns in the linear system. Let $\mathbf{u}^{*}$ denote the approximate solution to $\mathbf{u}$. Then, we define the error measure as 
\begin{equation*}\label{eqn:error_measure}
\textrm{err} = \left\| \mathbf{u}^{*} - \mathbf{u} \right\|_{L^{\infty}_{\tau}(L^{2}(\Omega))}.
\end{equation*} Also, the notation GMRES-$\mathcal{C}_{\alpha}$ denotes the GMRES solver applied with the preconditioner $\mathcal{C}_{\alpha}$.

\begin{example}
{\rm
\label{ex:example1}\cite{HuangHonChouLei2025} 
Consider the problem (\ref{timefractional}) with $\mathcal{L}=\Delta$,  $\Omega = (0, 1)^{2}, T=1$ and 
\begin{multline*}
    f(x_{1},x_{2},t) = \frac{6t^{3-\gamma}}{\Gamma(4-\gamma)}x_{1}^{3} x_{2}^{3} (1-x_{1})^{2} (1-x_{2})^{2}\\
    - t^{3} [x_{2}^{3}(1-x_{2})^{2}(20x_{1}^{3}-24x_{1}^{2}+6x_{1}) + x_{1}^{3}(1-x_{1})^{2}(20x_{2}^{3}-24x_{2}^{2}+6x_{2})].
\end{multline*}
The exact solution is $u(x_{1},x_{2},t) = t^{3}x_{1}^{3} x_{2}^{3} (1-x_{1})^{2} (1-x_{2})^{2}$.

We apply GMRES-$\mathcal{C}_{\alpha}$ to Example \ref{ex:example1}. In this case, 
the spatial discretization leads to the standard discrete Laplacian matrix 
$\Delta_h$. This matrix has a separable tensor-product structure and can be 
diagonalized efficiently by the discrete sine transforms. Consequently, the action 
of the block $\alpha$-circulant preconditioner can be implemented efficiently by 
combining FFTs in the temporal direction with discrete sine transforms in the 
spatial direction.

Tables \ref{tab:ex1_1}--\ref{tab:ex1_9} report the GMRES iteration counts, CPU 
times, and maximum errors for $\alpha=\tau^\gamma$ and for several values of 
$\gamma\in(0,1)$. The results show that the proposed preconditioner is highly 
robust with respect to both the temporal and spatial mesh sizes. In particular, 
the number of GMRES iterations remains essentially constant as $n$ and $m$ 
increase, requiring only two or three iterations in all reported cases. This 
behavior supports the mesh-size-independent convergence predicted by the theory. 
The CPU times increase moderately with the total number of degrees of freedom, 
reflecting the efficiency of the fast diagonalization-based implementation. The 
reported errors decrease consistently under mesh refinement, which verifies the 
accuracy of the underlying discretization. Overall, these results demonstrate 
that GMRES-$\mathcal{C}_{\alpha}$ provides an efficient, accurate, and robust 
solver for the considered time-fractional diffusion problem over a wide range of 
fractional orders $\gamma$.

 \begin{table}[]
\caption{Convergence results of GMRES-$\mathcal{C}_{\alpha}$ for Example \ref{ex:example1} with $\gamma=0.1$.}
\label{tab:ex1_1}
\centering
\begin{tabular}{@{}cccccc@{}}
\toprule
\multirow{2}{*}{$n$} & \multirow{2}{*}{$m+1$} & \multirow{2}{*}{DoF} & \multicolumn{3}{c}{GMRES-$\mathcal{C}_{\alpha}$} \\ \cmidrule(l){4-6} 
                          &          &          & Iter & CPU    & err      \\ \midrule
\multirow{4}{*}{$2^{5}$} & $2^{5}$ & 30752    & 3    & 0.0323 & 3.83E-07 \\
                          & $2^{6}$ & 127008   & 3    & 0.0731 & 4.84E-08 \\
                          & $2^{7}$ & 516128   & 3    & 0.2620 & 6.28E-09 \\
                          & $2^{8}$ & 2080800  & 3    & 1.2123 & 9.02E-10 \\ \midrule
\multirow{4}{*}{$2^{6}$} & $2^{5}$ & 61504    & 3    & 0.0467 & 5.26E-07 \\
                          & $2^{6}$ & 254016   & 3    & 0.1440 & 6.61E-08 \\
                          & $2^{7}$ & 1032256  & 3    & 0.5400 & 8.36E-09 \\
                          & $2^{8}$ & 4161600  & 3    & 3.0563 & 1.09E-09 \\ \midrule
\multirow{4}{*}{$2^{7}$} & $2^{5}$ & 123008   & 3    & 0.0955 & 7.33E-07 \\
                          & $2^{6}$ & 508032   & 3    & 0.2890 & 9.20E-08 \\
                          & $2^{7}$ & 2064512  & 3    & 1.1616 & 1.15E-08 \\
                          & $2^{8}$ & 8323200  & 3    & 6.4928 & 1.46E-09 \\ \midrule
\multirow{4}{*}{$2^{8}$} & $2^{5}$ & 246016   & 3    & 0.1548 & 1.03E-06 \\
                          & $2^{6}$ & 1016064  & 3    & 0.5682 & 1.29E-07 \\
                          & $2^{7}$ & 4129024  & 3    & 2.9477 & 1.62E-08 \\
                          & $2^{8}$ & 16646400 & 3    & 12.3298 & 2.03E-09 \\ \bottomrule
\end{tabular}
\end{table}

\begin{table}[]
\caption{Convergence results of GMRES-$\mathcal{C}_{\alpha}$ for Example \ref{ex:example1} with $\gamma=0.3$.}
\label{tab:ex1_3}
\centering
\begin{tabular}{@{}cccccc@{}}
\toprule
\multirow{2}{*}{$n$} & \multirow{2}{*}{$m+1$} & \multirow{2}{*}{DoF} & \multicolumn{3}{c}{GMRES-$\mathcal{C}_{\alpha}$} \\ \cmidrule(l){4-6} 
                          &          &          & Iter & CPU    & err      \\ \midrule
\multirow{4}{*}{$2^{5}$} & $2^{5}$ & 30752    & 3    & 0.0264 & 3.84E-07 \\
                          & $2^{6}$ & 127008   & 3    & 0.0765 & 5.08E-08 \\
                          & $2^{7}$ & 516128   & 3    & 0.2547 & 7.76E-09 \\
                          & $2^{8}$ & 2080800  & 3    & 1.2085 & 1.74E-09 \\ \midrule
\multirow{4}{*}{$2^{6}$} & $2^{5}$ & 61504    & 3    & 0.0401 & 5.22E-07 \\
                          & $2^{6}$ & 254016   & 3    & 0.1462 & 6.67E-08 \\
                          & $2^{7}$ & 1032256  & 3    & 0.5389 & 8.95E-09 \\
                          & $2^{8}$ & 4161600  & 3    & 3.0633 & 1.44E-09 \\ \midrule
\multirow{4}{*}{$2^{7}$} & $2^{5}$ & 123008   & 3    & 0.0819 & 7.26E-07 \\
                          & $2^{6}$ & 508032   & 3    & 0.2853 & 9.16E-08 \\
                          & $2^{7}$ & 2064512  & 3    & 1.1665 & 1.17E-08 \\
                          & $2^{8}$ & 8323200  & 3    & 6.5205 & 1.60E-09 \\ \midrule
\multirow{4}{*}{$2^{8}$} & $2^{5}$ & 246016   & 3    & 0.1536 & 1.02E-06 \\
                          & $2^{6}$ & 1016064  & 3    & 0.5445 & 1.28E-07 \\
                          & $2^{7}$ & 4129024  & 3    & 2.9294 & 1.61E-08 \\
                          & $2^{8}$ & 16646400 & 3    & 12.4051 & 2.07E-09 \\ \bottomrule
\end{tabular}
\end{table}

\begin{table}[]
\caption{Convergence results of GMRES-$\mathcal{C}_{\alpha}$ for Example \ref{ex:example1} with $\gamma=0.5$.}
\label{tab:ex1_5}
\centering
\begin{tabular}{@{}cccccc@{}}
\toprule
\multirow{2}{*}{$n$} & \multirow{2}{*}{$m+1$} & \multirow{2}{*}{DoF} & \multicolumn{3}{c}{GMRES-$\mathcal{C}_{\alpha}$} \\ \cmidrule(l){4-6} 
                          &          &          & Iter & CPU    & err      \\ \midrule
\multirow{4}{*}{$2^{5}$} & $2^{5}$ & 30752    & 3    & 0.0246 & 3.96E-07 \\
                          & $2^{6}$ & 127008   & 3    & 0.0769 & 5.91E-08 \\
                          & $2^{7}$ & 516128   & 3    & 0.2516 & 1.26E-08 \\
                          & $2^{8}$ & 2080800  & 3    & 1.2182 & 4.38E-09 \\ \midrule
\multirow{4}{*}{$2^{6}$} & $2^{5}$ & 61504    & 3    & 0.0411 & 5.24E-07 \\
                          & $2^{6}$ & 254016   & 3    & 0.1468 & 7.03E-08 \\
                          & $2^{7}$ & 1032256  & 3    & 0.5351 & 1.13E-08 \\
                          & $2^{8}$ & 4161600  & 3    & 3.0927 & 2.77E-09 \\ \midrule
\multirow{4}{*}{$2^{7}$} & $2^{5}$ & 123008   & 3    & 0.0720 & 7.20E-07 \\
                          & $2^{6}$ & 508032   & 3    & 0.2787 & 9.26E-08 \\
                          & $2^{7}$ & 2064512  & 3    & 1.1326 & 1.28E-08 \\
                          & $2^{8}$ & 8323200  & 3    & 6.5514 & 2.24E-09 \\ \midrule
\multirow{4}{*}{$2^{8}$} & $2^{5}$ & 246016   & 3    & 0.1490 & 1.01E-06 \\
                          & $2^{6}$ & 1016064  & 3    & 0.5388 & 1.27E-07 \\
                          & $2^{7}$ & 4129024  & 3    & 2.9496 & 1.65E-08 \\
                          & $2^{8}$ & 16646400 & 3    & 12.4298 & 2.37E-09 \\ \bottomrule
\end{tabular}
\end{table}

\begin{table}[]
\caption{Convergence results of GMRES-$\mathcal{C}_{\alpha}$ for Example \ref{ex:example1} with $\gamma=0.7$.}
\label{tab:ex1_7}
\centering
\begin{tabular}{@{}cccccc@{}}
\toprule
\multirow{2}{*}{$n$} & \multirow{2}{*}{$m+1$} & \multirow{2}{*}{DoF} & \multicolumn{3}{c}{GMRES-$\mathcal{C}_{\alpha}$} \\ \cmidrule(l){4-6} 
                          &          &          & Iter & CPU    & err      \\ \midrule
\multirow{4}{*}{$2^{5}$} & $2^{5}$ & 30752    & 3    & 0.0294 & 4.39E-07 \\
                          & $2^{6}$ & 127008   & 3    & 0.0739 & 8.47E-08 \\
                          & $2^{7}$ & 516128   & 3    & 0.2532 & 2.69E-08 \\
                          & $2^{8}$ & 2080800  & 3    & 1.2220 & 1.17E-08 \\ \midrule
\multirow{4}{*}{$2^{6}$} & $2^{5}$ & 61504    & 3    & 0.0517 & 5.44E-07 \\
                          & $2^{6}$ & 254016   & 3    & 0.1476 & 8.43E-08 \\
                          & $2^{7}$ & 1032256  & 3    & 0.5299 & 1.95E-08 \\
                          & $2^{8}$ & 4161600  & 3    & 3.0454 & 7.20E-09 \\ \midrule
\multirow{4}{*}{$2^{7}$} & $2^{5}$ & 123008   & 3    & 0.0791 & 7.25E-07 \\
                          & $2^{6}$ & 508032   & 3    & 0.2790 & 9.98E-08 \\
                          & $2^{7}$ & 2064512  & 3    & 1.1517 & 1.73E-08 \\
                          & $2^{8}$ & 8323200  & 3    & 6.4659 & 4.82E-09 \\ \midrule
\multirow{4}{*}{$2^{8}$} & $2^{5}$ & 246016   & 3    & 0.1562 & 9.99E-07 \\
                          & $2^{6}$ & 1016064  & 3    & 0.5391 & 1.30E-07 \\
                          & $2^{7}$ & 4129024  & 3    & 2.9291 & 1.89E-08 \\
                          & $2^{8}$ & 16646400 & 3    & 12.3111 & 3.81E-09 \\ \bottomrule
\end{tabular}
\end{table}

\begin{table}[]
\caption{Convergence results of GMRES-$\mathcal{C}_{\alpha}$ for Example \ref{ex:example1} with $\gamma=0.9$.}
\label{tab:ex1_9}
\centering
\begin{tabular}{@{}cccccc@{}}
\toprule
\multirow{2}{*}{$n$} & \multirow{2}{*}{$m+1$} & \multirow{2}{*}{DoF} & \multicolumn{3}{c}{GMRES-$\mathcal{C}_{\alpha}$} \\ \cmidrule(l){4-6} 
                          &          &          & Iter & CPU    & err      \\ \midrule
\multirow{4}{*}{$2^{5}$} & $2^{5}$ & 30752    & 3    & 0.0258 & 5.65E-07 \\
                          & $2^{6}$ & 127008   & 3    & 0.0757 & 1.58E-07 \\
                          & $2^{7}$ & 516128   & 3    & 0.2484 & 6.51E-08 \\
                          & $2^{8}$ & 2080800  & 3    & 0.9308 & 3.09E-08 \\ \midrule
\multirow{4}{*}{$2^{6}$} & $2^{5}$ & 61504    & 3    & 0.0395 & 6.25E-07 \\
                          & $2^{6}$ & 254016   & 3    & 0.1470 & 1.33E-07 \\
                          & $2^{7}$ & 1032256  & 3    & 0.5353 & 4.60E-08 \\
                          & $2^{8}$ & 4161600  & 3    & 2.3613 & 2.07E-08 \\ \midrule
\multirow{4}{*}{$2^{7}$} & $2^{5}$ & 123008   & 3    & 0.0712 & 7.72E-07 \\
                          & $2^{6}$ & 508032   & 3    & 0.2811 & 1.31E-07 \\
                          & $2^{7}$ & 2064512  & 3    & 1.1358 & 3.51E-08 \\
                          & $2^{8}$ & 8323200  & 3    & 5.0067 & 1.42E-08 \\ \midrule
\multirow{4}{*}{$2^{8}$} & $2^{5}$ & 246016   & 2    & 0.1409 & 1.02E-06 \\
                          & $2^{6}$ & 1016064  & 2    & 0.5366 & 1.49E-07 \\
                          & $2^{7}$ & 4129024  & 2    & 2.9500 & 3.04E-08 \\
                          & $2^{8}$ & 16646400 & 2    & 9.6072 & 1.02E-08 \\ \bottomrule
\end{tabular}
\end{table}

}
\end{example}

\begin{example}
{\rm
\cite{LinNgWathen2021} \label{ex:example3} In this example, we consider the evolutionary ADE defined in
\eqref{ADE_appl} with \(d=2\), \(\Omega=(-1,1)^2\), \(T=3\),
\(\epsilon=1/200\), \(u_0=f=0\), and $\mathbf b=\left(-\sin(\pi/6),\cos(\pi/6)\right)$.
The boundary data are given by
\begin{equation*}
    \phi(x_1,x_2) = \begin{cases} 0, ~~ (x_1,x_2)\in (\{-1\}\times[-1,1] )\cup([-1,0)\times\{-1\})\cup([-1,1]\times\{1\}),\\
        1, ~~ (x_1,x_2)\in (\{1\}\times (-1,1)) \cup ([0,1]\times\{-1\}).
    \end{cases}
\end{equation*}
For the shifted spatial systems arising in the application of the
preconditioner, we use a geometric multigrid method with one Gauss--Seidel
pre-smoothing step and no post-smoothing step.

Table~\ref{tab:ex3} reports the iteration counts and CPU times of
GMRES-\(\mathcal{C}_{\alpha}\) with
\(\alpha=\tau(\tau+\epsilon+\sum_{i=1}^{2}h_i)\).
The number of GMRES iterations remains essentially independent of both the
spatial mesh size and the number of time steps. These results demonstrate
the efficiency and robustness of the proposed method for solving the
resulting linear systems, even when the underlying spatial operators cannot
be diagonalized by fast transform methods.

\begin{table}[]
\caption{Convergence results of GMRES-$\mathcal{C}_{\alpha}$ for Example \ref{ex:example3} with $\alpha=\tau(\tau+\epsilon+\sum\limits_{i=1}^{2}h_i)$.}
\label{tab:ex3}
\centering
\begin{tabular}{@{}ccccc@{}}
\toprule
\multirow{2}{*}{$n$} & \multirow{2}{*}{$m+1$} & \multirow{2}{*}{DoF} & \multicolumn{2}{c}{GMRES-$\mathcal{C}_{\alpha}$} \\ \cmidrule(l){4-5} 
 &  &  & Iter & CPU \\ \midrule
\multirow{4}{*}{$96$} & $2^{5}$ & 92256 & 3 & 2.5805 \\
 & $2^{6}$ & 381024 & 3 & 8.3054 \\
 & $2^{7}$ & 1548384 & 2 & 25.0399 \\
 & $2^{8}$ & 6242400 & 2 & 96.4094 \\ \midrule
\multirow{4}{*}{$192$} & $2^{5}$ & 184512 & 2 & 4.1665 \\
 & $2^{6}$ & 762048 & 2 & 10.6643 \\
 & $2^{7}$ & 3096768 & 2 & 44.4604 \\
 & $2^{8}$ & 12484800 & 2 & 177.6567 \\ \midrule
\multirow{4}{*}{$384$} & $2^{5}$ & 369024 & 2 & 6.7361 \\
 & $2^{6}$ & 1524096 & 2 &  17.6519\\
 & $2^{7}$ & 6193536 & 2 & 75.8716 \\
 & $2^{8}$ & 24969600 & 2 & 311.5289 \\ \midrule
\multirow{4}{*}{$768$} & $2^{5}$ & 738048 & 2 & 8.5707 \\
 & $2^{6}$ & 3048192 & 2 & 28.9159 \\
 & $2^{7}$ & 12387072 & 2 & 120.2901 \\
 & $2^{8}$ & 49939200 & 2 & 532.3264 \\ \bottomrule
\end{tabular}
\end{table}

}
\end{example}

\begin{example}
{\rm
\label{ex:example2}\cite{Lin_Hon_2025} 
In the last example, we present numerical results for a case that is not covered by our theoretical analysis. This example illustrates the
applicability of the proposed preconditioner beyond the assumptions required
by the theory.

Consider the following wave equation with variable diffusion coefficients:
\begin{equation}\label{wave}
\begin{small}
\left\{
\begin{aligned}
&u_{tt}(\boldsymbol{x},t) = \nabla \cdot (a(\boldsymbol{x})\nabla u(\boldsymbol{x},t))+f(\boldsymbol{x},t) ,~~\boldsymbol{x}\in\Omega\subset \mathbb{R}^d,~~t\in(0,T],\\
&u(\boldsymbol{x},t)=0, \quad \boldsymbol{x}\in\partial\Omega,~~t\in(0,T],\\
&u(\boldsymbol{x},0)=\psi_0(\boldsymbol{x}), u_{t}(\boldsymbol{x},0)=\psi_1(\boldsymbol{x}),~\boldsymbol{x}\in\Omega,
\end{aligned}
\right.
\end{small}
\end{equation}
where $a(\boldsymbol{x})$ is a known positive function. The corresponding all-at-once linear system is given by

\begin{equation}
\begin{bmatrix}
    L_{h}&&&&\\
    -2I_{M}&L_{h}&&&\\
    L_{h}&-2I_{M}&L_{h}&&\\
     &\ddots&\ddots&\ddots& \\
     & & L_{h} & -2I_{M} & L_{h}
\end{bmatrix}
\begin{bmatrix}
    \mathbf{u}^{(1)}\\
    \mathbf{u}^{(2)}\\
    \mathbf{u}^{(3)}\\
    \vdots\\
    \mathbf{u}^{(n)}
\end{bmatrix}
=
\tau^2 \begin{bmatrix}
    \mathbf{f}^{(0)} + \Psi_{1}/\tau + \Psi_{0}/\tau^2\\
    \mathbf{f}^{(1)} - L_h\Psi_{0}/\tau^2\\
    \mathbf{f}^{(2)}\\
    \vdots\\
    \mathbf{f}^{(n-1)}
\end{bmatrix},
\end{equation}
where $L_{h} = I_{M} - \frac{\tau^2}{2}\Delta_{h} \in \mathbb{R}^{M \times M}$ and $\Delta_{h}$ is the central difference discretization of $\nabla \cdot (a(\boldsymbol{x})\nabla)$. 

We remark that the theoretical analysis of our preconditioner relies on Assumption \ref{akassumps}. In the present experiments, the matrix $A_k$ are Hermitian but do not satisfy this assumption. Nevertheless, the numerical results show that the preconditioner remains
highly effective and yields rapid convergence. This suggests that
Assumption~\ref{akassumps} provides sufficient, but not necessary,
conditions for robust performance.

In this example, we take $d=2, \Omega = (0,1)^2, T=1, \psi_0(x) = \psi_1(x) = x_{2}(1-x_{2})x_{1}(1-x_{1}), a(x) = (30 + \sin(x_{1})^{2})(30 + \sin(x_{2})^{2}),$
\begin{multline*}
    f(x,t) = \exp(t)[x_{1}(1-x_{1})x_{2}(1-x_{2}) - \sin(2x_{1})(30 + \sin(x_{2})^{2})(1-2x_{1})x_{2}(1-x_{2})\\
    - \sin(2x_{2})(30 + \sin(x_{1})^{2})(1-2x_{2})x_{1}(1-x_{1}) + 2a(x)(x_{2}(1-x_{2}) + x_{1}(1-x_{1}))].
\end{multline*}

Since the variable-coefficient spatial discretization $\Delta_{h}$  is not diagonalizable by fast sine
transforms, the shifted spatial systems in the preconditioner cannot be
inverted directly by fast transform techniques. Instead, these systems are
solved approximately by a V-cycle geometric multigrid method with
Gauss--Seidel pre-smoothing and no post-smoothing.

Table~\ref{tab:ex2} reports the iteration counts, CPU times, and errors of
GMRES-\(\mathcal C_\alpha\) with \(\alpha=10^{-4}\). Here \(\alpha\) is
fixed at \(10^{-4}\) because the general theorem provides only an implicit
fixed-matrix bound, and no computable model-specific uniform bound is
available. The results show that GMRES-\(\mathcal C_\alpha\) achieves
mesh-independent convergence with very low iteration counts, confirming the
effectiveness of the proposed solver for variable-coefficient wave
equations.

\begin{table}[]
\caption{Convergence results of GMRES-$\mathcal{C}_{\alpha}$ for Example \ref{ex:example2} with $\alpha=10^{-4}$.}
\label{tab:ex2}
\centering
\begin{tabular}{@{}cccccc@{}}
\toprule
\multirow{2}{*}{$n$} & \multirow{2}{*}{$m+1$} & \multirow{2}{*}{DoF} & \multicolumn{3}{c}{GMRES-$\mathcal{C}_{\alpha}$} \\ \cmidrule(l){4-6} 
                          &          &         & Iter & CPU     & err      \\ \midrule
\multirow{4}{*}{$2^{4}$} & $2^{4}$ & 3600    & 2    & 0.4446  & 2.09E-03 \\
                          & $2^{5}$ & 15376   & 2    & 0.3586  & 2.09E-03 \\
                          & $2^{6}$ & 63504   & 2    & 1.0137 & 2.09E-03 \\
                          & $2^{7}$ & 258064  & 2    & 3.4103  & 2.09E-03 \\ \midrule
\multirow{4}{*}{$2^{5}$} & $2^{4}$ & 7200    & 2    & 0.3212  & 9.83E-04 \\
                          & $2^{5}$ & 30752   & 2    & 0.7122  & 9.82E-04 \\
                          & $2^{6}$ & 127008  & 2    & 2.0444  & 9.82E-04 \\
                          & $2^{7}$ & 516128  & 2    & 7.0365  & 9.82E-04 \\ \midrule
\multirow{4}{*}{$2^{6}$} & $2^{4}$ & 14400   & 3    & 0.8491  & 3.64E-04 \\
                          & $2^{5}$ & 61504   & 3    & 1.8993  & 3.64E-04 \\
                          & $2^{6}$ & 254016  & 3    & 5.3666  & 3.64E-04 \\
                          & $2^{7}$ & 1032256 & 3    & 18.4513  & 3.64E-04 \\ \midrule
\multirow{4}{*}{$2^{7}$} & $2^{4}$ & 28800   & 3    & 1.6961  & 1.25E-04 \\
                          & $2^{5}$ & 123008  & 3    & 3.6844  & 1.24E-04 \\
                          & $2^{6}$ & 508032  & 3    & 10.7498 & 1.24E-04 \\
                          & $2^{7}$ & 2064512 & 3    & 37.2224 & 1.24E-04 \\ \bottomrule
\end{tabular}
\end{table}

}
\end{example}

\section{Conclusions}\label{sec:conclusion}

In this work, we have established a unified convergence theory for GMRES applied to general nonsingular block lower triangular Toeplitz systems preconditioned by block $\alpha$-circulant matrices. By deriving rigorous estimates for the admissible choice of the parameter $\alpha$, we proved mesh-size-independent convergence of the preconditioned GMRES method for a broad class of block Toeplitz systems. The proposed framework consolidates and extends several previously case-specific analyses and provides a systematic way to design block $\alpha$-circulant preconditioners with provable convergence guarantees.

The applicability of the theory was demonstrated through two representative classes of time-dependent PDE problems, namely time-fractional diffusion equations and evolutionary advection-diffusion equations. In both cases, the theoretical estimates yield practical choices of $\alpha$, and the numerical experiments confirm the predicted convergence behavior and the computational efficiency of the resulting solvers.

Beyond the examples considered here, the proposed analysis provides a foundation for the further development of ParaDiag-type preconditioners for more complex all-at-once systems involving block Toeplitz structures. In particular, the framework may be useful for problems arising in PDE-constrained optimization, where robust and parallelizable solvers are required.

\section*{Acknowledgments}
The authors gratefully acknowledge Po Yin Fung for his assistance with the earlier numerical experiments. The work of Xue-lei Lin was supported by research grant: 12301480 from NSFC. The work of Sean Hon was supported in part by NSFC under grant 12401544.

\bibliographystyle{plain}

\begin{thebibliography}{10}




\bibitem{beckermann2005some}
Bernhard Beckermann, Sergei A. Goreinov, and Eugene E. Tyrtyshnikov.
\newblock {Some remarks on the Elman estimate for GMRES}.
\newblock {\em SIAM Journal on Matrix Analysis and Applications}, 27(3):772--778, 2005.

\bibitem{Bertaccini_Ng_2003}
Daniele Bertaccini and Michael K. Ng.
\newblock {Block $\omega$-circulant preconditioners for the systems of differential equations}.
\newblock {\em Calcolo}, 40(2):71--90, 2003.

\bibitem{BiniLatoucheMeini}
Dario A. Bini, Guy Latouche, and Beatrice Meini.
\newblock{\em Numerical Methods for Structured Markov Chains}.
\newblock{Oxford University Press}, New York, 2005.

\bibitem{ChanPottsSteidl2001}
Raymond H. Chan, Daniel Potts, and Gabriele Steidl.
\newblock Preconditioners for non-Hermitian Toeplitz systems.
\newblock {\em Numerical Linear Algebra with Applications}, 8:83--98, 2001.


\bibitem{chan2007introduction}
Raymond H.-F. Chan and Xiao-Qing Jin.
\newblock  An introduction to iterative Toeplitz solvers.
\newblock Society for Industrial and Applied Mathematics, 2007.

\bibitem{PottsSteidl2001}
Daniel Potts and Gabriele Steidl.
\newblock Preconditioning of Hermitian block-Toeplitz-Toeplitz-block matrices by level-1 preconditioners.
\newblock In V. Olshevsky, editor, {\em Structured Matrices in Mathematics, Computer Science, and Engineering II}, pages 193--212, 2001.

\bibitem{GanderWuZhou2025}
Martin J. Gander, Shu-Lin Wu, and Tao Zhou.
\newblock {Time parallelization for hyperbolic and parabolic problems}.
\newblock {\em Acta Numerica}, 34:385--489, 2025.

\bibitem{golub2013matrix}
G.~H. Golub and C.~F. Van Loan.
\newblock {\em Matrix Computations}, 4th edition.
\newblock The Johns Hopkins University Press, Baltimore, MD, 2013.

\bibitem{hondongSC2023}
Sean Hon, Jiamei Dong, and Stefano Serra-Capizzano.
\newblock {A preconditioned MINRES method for optimal control of wave equations and its asymptotic spectral distribution theory}. 
\newblock {\em SIAM Journal on Matrix Analysis and Applications}, 44(4):1477--1509, 2023.

\bibitem{Hon_Fung_Lin_2026}
Sean Y. Hon, Po Yin Fung, and Xue-lei Lin.
\newblock {An optimal diagonalization-based preconditioner for parabolic optimal control problems}.
\newblock {\em SIAM Journal on Matrix Analysis and Applications}, 47(1):214--243, 2026.

\bibitem{HuangHonChouLei2025}
Yuan-Yuan Huang, Sean Y. Hon, Lot-Kei Chou, and Siu-Long Lei.
\newblock{Optimal preconditioners for nonsymmetric multilevel Toeplitz systems with application to solving nonlocal evolutionary partial differential equations.}
\newblock{\em Numerical Linear Algebra with Applications}, 32(3): e70025, 2025.

\bibitem{LiLinHonWU_2024}
Congcong Li, Xuelei Lin, Sean Hon, and Shu-Lin Wu.
\newblock {A preconditioned MINRES method for block lower triangular Toeplitz systems}.
\newblock {\em Journal of Scientific Computing}, 100:63, 2024.

\bibitem{lin2018separable}
Xuelei Lin, Michael K. Ng, and Haiwei Sun.
\newblock A separable preconditioner for time-space fractional Caputo-Riesz diffusion equations.
\newblock {\em Numerical Mathematics: Theory, Methods and Applications}, 11(4):827--853, 2018.

\bibitem{lin2021parallel}
Xue-Lei Lin, Michael K. Ng, and Yajing Zhi.
\newblock A parallel-in-time two-sided preconditioning for all-at-once system from a non-local evolutionary equation with weakly singular kernel.
\newblock {\em Journal of Computational Physics}, 434:110221, 2021.

\bibitem{linlung2016}
Xue-lei Lin, Xin Lu,  Michael K. Ng, and Hai-Wei Sun. 
\newblock{A fast accurate approximation method with multigrid solver for two-dimensional fractional sub-diffusion equation}.
\newblock{\em Journal of Computational Physics}, 323:204--218, 2016.

\bibitem{Lin_Hon_2025}
Xue-lei Lin and Sean Hon.
\newblock {A block $\alpha$-circulant based preconditioned MINRES method for wave equations}.
\newblock {\em Applied Numerical Mathematics}, 209:258--274, 2025.

\bibitem{LinNgWathen2021}
Xue-lei Lin, Michael K. Ng, and Andy Wathen.
\newblock{Preconditioners for multilevel Toeplitz linear systems from steady-state and evolutionary advection-diffusion equations.} \newblock{\em Applied Numerical Mathematics}, 161: 469-488, 2021.

\bibitem{Lin_Wu_2024}
Xuelei Lin and Shu-Lin Wu.
\newblock {A parallel-in-time preconditioner for Crank–Nicolson discretization of a parabolic optimal control problem}.
\newblock {\em Journal of Computational and Applied Mathematics}, 451:116106, 2024.

\bibitem{doi:10.1137/20M1316354}
Xue-lei Lin and Michael Ng.
\newblock {An all-at-once preconditioner for evolutionary partial differential equations}.
\newblock {\em SIAM Journal on Scientific Computing}, 43(4):A2766--A2784, 2021.

\bibitem{doi:10.1137/19M1309869}
Jun Liu and Shu-Lin Wu.
\newblock {A fast block $\alpha$-circulant preconditioner for all-at-once systems from wave equations}.
\newblock {\em SIAM Journal on Matrix Analysis and Applications},
41(4):1912--1943, 2020.

\bibitem{doi:10.1137/16M1062016}
Eleanor McDonald, Jennifer Pestana, and Andy Wathen.
\newblock{Preconditioning and iterative solution of all-at-once systems for evolutionary partial differential equations}.
\newblock{\em SIAM Journal on Scientific Computing}, 40(2):A1012-A1033, 2018.

\bibitem{saad2003iterative}
Yousef Saad.
\newblock{\em Iterative Methods for Sparse Linear Systems}. 
\newblock{2nd ed., SIAM}, 2003.

\bibitem{Saad_Schultz_1986}
Youcef Saad and Martin H. Schultz.
\newblock {GMRES: a generalized minimal residual algorithm for solving nonsymmetric linear systems}. 
\newblock {SIAM Journal on Scientific and Statistical Computing}, 7(3):856-869, 1986.

\bibitem{varah1975}
James M. Varah.
\newblock {A lower bound for the smallest singular value of a matrix}.
\newblock {\em Linear Algebra and its Applications}, 11(1):3--5, 1975.

\bibitem{zhao2023}
Yong-Liang Zhao, Xian-Ming Gu, and Hu Li.
\newblock {A bilateral preconditioning for an {L}2-type all-at-once system from time-space non-local evolution equations with a weakly singular kernel}.
\newblock {\em Computers \& Mathematics with Applications}, 148:200--210, 2023.

\bibitem{zhang2024}
Jianhua Zhang and Guo Xu.
\newblock {A novel $\alpha$-absolute value preconditioner for all-at-once systems from heat equations}.
\newblock {\em Computers \& Mathematics with Applications}, 165:196--204, 2024.


\end{thebibliography}

\end{document}